\documentclass[a4paper,11pt,reqno]{amsart}
\usepackage{tikz}
\usetikzlibrary{decorations.markings,arrows.meta}
\usepackage{amssymb,amsmath}

\usepackage{amsmath,amsthm,amssymb,amsfonts,amsbsy,mathrsfs}
\usepackage{enumitem}
\usepackage{geometry}
\usepackage[backref=page,hyperindex=true, colorlinks=true, linkcolor=red, citecolor=blue, urlcolor=blue]{hyperref}

\usepackage{comment}

\usepackage{soul,color}
\usepackage{array}
\usepackage{wrapfig}
\usepackage{tabularx}
\usepackage{cancel}

\theoremstyle{plain}

\newtheorem{mainthm}{Theorem}

\newtheorem{mainclly}[mainthm]{Corollary}
\newtheorem*{conj*}{Conjecture}
\newtheorem*{cor*}{Corollary}
\newtheorem{theorem}{Theorem}[section]

\newtheorem{proposition}[theorem]{Proposition}
\newtheorem{corollary}[theorem]{Corollary}
\newtheorem{lemma}[theorem]{Lemma}

\newtheorem{claim}{Claim}

\theoremstyle{definition}
\newtheorem*{def*}{Definition}
\newtheorem{remark}[theorem]{Remark}

\newtheorem{definition}[theorem]{Definition}

\newcommand{\Mf}{\mathcal{M}_f(X)}
\newcommand{\Mef}{\mathcal{M}^{e}_f(X)}
\newcommand{\Ptop}{P_{\mathrm{top}}}
\newcommand{\htop}{h_{\mathrm{top}}}
\DeclareMathOperator{\Dom}{Dom}

\newcommand{\SA}{{\mathcal A}}
\newcommand{\SB}{{\mathcal B}}
\newcommand{\SC}{{\mathcal C}}

\newcommand{\SE}{{\mathcal E}}

\newcommand{\SM}{{\mathcal M}}

\newcommand{\SP}{{\mathcal P}}

\newcommand{\al} {\alpha}       
\newcommand{\be} {\beta}

\renewcommand{\epsilon}{\varepsilon}

\newcommand{\Z}{\mathbb{Z}}

\newcommand{\R}{\mathbb{R}}
\newcommand{\eps}{\varepsilon}

\makeatletter
\newcommand{\tpitchfork}{
  \vbox{
    \baselineskip\z@skip
    \lineskip-.52ex
    \lineskiplimit\maxdimen
    \m@th
    \ialign{##\crcr\hidewidth\smash{$-$}\hidewidth\crcr$\pitchfork$\crcr}
  }
}
\makeatother

\numberwithin{equation}{section}

\title{Phase separation and phase transitions at prescribed temperatures}

\author{Alexander Arbieto}
\address[A. Arbieto]{
	Universidade Federal do Rio de Janeiro, Instituto de Matem\'atica,
	Av. Athos da Silveira Ramos, 149,
	21941-909, Rio de Janeiro,
}
\email{arbieto@im.ufrj.br}

\author{Walter Britto}
\address[W. Britto]{
	Universidade Federal do Rio de Janeiro, Instituto de Matem\'atica,
	Av. Athos da Silveira Ramos, 149,
	21941-909, Rio de Janeiro,
}
\email{walter\_britto@ufrj.br}

\author{Elias Rego}
\address[E. Rego]{School of Mathematical Sciences, Dalian University of Technology, Dalian 116024, P.R. China}
\email{rego@dlut.edu.cn}


\begin{document}

\begin{abstract}
We investigate the mechanisms that activate phase transitions in discrete-time dynamical systems and the nature of the phases coexisting at them. Our main result shows that first-order phase transitions can be placed at will under weak hyperbolicity. Given any Lipschitz entropy-expansive map with $n+1$
 disjoint sharply isolated invariant sets of distinct positive entropies, we construct a continuous potential whose pressure function has exactly $n$
 first-order phase transitions. At each transition, the coexisting pure phases are the measures of maximal entropy of two of the pieces. These local hypotheses hold for a large class of systems, including Anosov diffeomorphisms, some partially hyperbolic diffeomorphisms with one-dimensional center, some partially hyperbolic skew products, and a several clasees of of symbolic systems. The transitions we obtain are of phase-separation type, that is, between the averages of the coexisting phases, maximal entropy is attained only by non-ergodic measures. We show that this property characterizes first-order transitions without pure phases in the interior of the subdifferential, and identify two mechanisms behind it: a gap in the set of ergodic averages and an entropy deficit of ergodic measures, the only possibility when ergodic measures are dense.

\end{abstract}
\maketitle
\section{Introduction}

A central question in the theory of dynamical systems is to describe complex long-term behavior. Two languages are widely applied to pursue this direction, and the subject lives largely in the dictionary between them. The topological one is written in terms of orbits, recurrence, expansiveness and topological entropy; the ergodic one in terms of invariant measures, Birkhoff averages, decay of correlations and large deviations. Neither was developed in isolation from the natural sciences. A substantial part of the systems one wishes to understand, such as lattice models, Markov chains and flows generated by vector fields, originate in physics or in probability theory, and so do several of the tools brought to bear on them.

The clearest case in point is thermodynamic formalism, introduced into dynamics by Sinai, Ruelle and Bowen \cite{Bo75,Ru78,Si72} on the model of statistical mechanics. One fixes a continuous potential $\varphi$, thought of as a weight assigned to orbit segments through its Birkhoff sums, and forms the topological pressure, which balances the complexity of the system against the cost recorded by $\varphi$. The variational principle identifies it with a supremum over invariant measures, and the measures attaining it are called equilibrium states, the dynamical counterpart of the Gibbs states. For uniformly hyperbolic systems and H\"older potentials, the resulting picture is a very orderly one. The equilibrium state is unique, it satisfies a Gibbs property, correlations decay exponentially, and the pressure varies real-analytically with the potential \cite{Bo75,Ru78}. That regularity is not a formal convenience. It underlies the construction of physical measures \cite{BR75}, the asymptotic counting of closed orbits, the meromorphy of dynamical zeta functions \cite{PP90}, and the multifractal description of pointwise dimensions and Lyapunov spectra \cite{Pe97}.

What happens when the regularity fails is the subject of the present paper. Following the terminology inherited from statistical physics, one says that the system undergoes a phase transition when it admits a continuous potential whose pressure function ceases to be analytic. The transition represents an abrupt qualitative change in the statistical description of the system as a parameter varies, and it is the mathematical shadow of phenomena such as melting or spontaneous magnetization. What changes state here is not matter, but the regularity of a thermodynamic function. Since the first examples, due to Hofbauer \cite{Ho77}, phase transitions have been exhibited in a remarkable variety of settings: maps with indifferent fixed points \cite{Lo,PS}, countable Markov shifts \cite{Sa01}, the quadratic family \cite{CR1,CR2,CR3}, multimodal and non-uniformly hyperbolic interval maps \cite{IT10}, step skew products \cite{DGR11}, surface diffeomorphisms \cite{BV24}, non-transitive $C^1$ diffeomorphisms and vector fields, where they are generic \cite{ABR26}, and symbolic systems with prescribed sets of transitions \cite{KQW,KQ,HLT}.

The borrowing of vocabulary from physics is more than terminological. A one-dimensional lattice gas with finite-range or exponentially decaying interactions is, after coding, a subshift of finite type with a H\"older potential, and the transfer operator method that computes its free energy is the same one that produces equilibrium states in dynamics; from this point of view, the absence of phase transitions in one dimension and their presence in the models of Onsager and of Lee and Yang \cite{On44,YL52} have exact dynamical analogues. So far, however, the dictionary has been used mostly in one direction, namely to decide \emph{whether} a given system admits phase transitions. In statistical mechanics, the more informative question is \emph{what} a transition looks like, that is, which phases coexist at it. At a first-order transition, the pure phases, namely the extremal equilibrium states, carry different values of an order parameter, and a state constrained to an intermediate value of this parameter is not a new phase: it is a mixture of the coexisting ones. This is the phenomenon of \emph{phase separation}, which lies behind Maxwell's construction in the theory of the liquid--gas transition. In the Ising model on $\Z^d$, $d\ge2$, below the critical temperature, for instance, every translation-invariant Gibbs state is a convex combination of the plus and the minus phases \cite{Aizenman80,Higuchi81,Bodineau06}, so that intermediate magnetizations are realized only by mixtures.

 We show that first-order phase transitions can be placed at any prescribed temperatures in every entropy-expansive system carrying horseshoes, and that the phases coexisting at them can be completely described: at each transition, the pure phases are the measures of maximal entropy of two pieces of the system, and intermediate values of the order parameter are realized only by mixtures. In other words, the transitions we produce are of phase-separation type. We then show that phase separation has an exact dynamical counterpart, which can be detected on ergodic measures alone and which characterizes a natural class of first-order phase transitions. For this purpose, we bring convex analysis to bear on the pair formed by the pressure function and the localized entropy function, which are conjugate to one another in the sense of Legendre and Fenchel. The gain is that the two objects record the same information in complementary ways: a corner of the pressure is an affine stretch of the localized entropy, and the loss of differentiability can be detected on whichever side is easier to control. The localized entropy, however, is computed over all invariant measures, whereas phases are ergodic. Phase separation is precisely the situation in which these two points of view disagree, and this disagreement is the information we exploit. We now state our main results.

\subsection{Pressure functions, phases and the localized entropy}\label{ss:setting}

To improve the readability of this introduction, we define only the basic concepts needed to state our main results, and refer the reader to Section~2 for precise definitions. Let $X$ be a compact metric space. In our setting, a dynamical system is given by a continuous surjective map $f\colon X\to X$, and a continuous potential is a continuous map $\varphi\colon X\to\R$. We write $\Mf$ and $\Mef$ for the sets of $f$-invariant and of ergodic Borel probability measures on $X$, endowed with the weak$^*$ topology. By the celebrated variational principle, the topological pressure of $f$ with respect to $\varphi$ is
$$
\Ptop(f,\varphi)=\sup\Big\{h_\mu(f)+\int\varphi\,d\mu \,:\, \mu\in\Mf\Big\},
$$
where $h_\mu(f)$ denotes the metric entropy of $f$ with respect to $\mu$; the measures attaining the supremum are the \emph{equilibrium states} of $\varphi$. Throughout this introduction we assume that the entropy map $\mu\mapsto h_\mu(f)$ is upper semicontinuous, as is the case, for instance, when $f$ is entropy-expansive in the sense of Bowen \cite{Bowen72}. Then the equilibrium states of $\varphi$ exist and form a compact face of $\Mf$, whose extreme points are ergodic. Borrowing once more the language of physics, we call these ergodic equilibrium states the \emph{pure phases} of $\varphi$.

\begin{definition}\label{def:PT}
The \emph{pressure function} of a continuous potential $\varphi$ is the map $P_\varphi\colon\R\to\R$ given by $P_\varphi(t)=\Ptop(f,t\varphi)$. Following \cite{BC}, we say that $\varphi$ has a \emph{phase transition} at $t_0$ if $P_\varphi$ is not analytic at $t_0$, and that this phase transition is of \emph{first order} if $P_\varphi$ is not differentiable at $t_0$. We say that $f$ has a phase transition if some continuous potential does.
\end{definition}

Being convex, $P_\varphi$ is differentiable at all but countably many points, and its subdifferential $\partial P_\varphi(t)$ is the interval formed by the averages $\int\varphi\,d\mu$ of the equilibrium states $\mu$ of $t\varphi$ (see \cite{Walters82} and Corollary \ref{cor:subdiff}). Consequently, $\varphi$ has a first-order phase transition at $t_0$ if and only if $t_0\varphi$ has two pure phases with distinct averages of $\varphi$. In other words, $\varphi$ plays the role of an order parameter, and the phases coexisting at $t_0$ are distinguished by its value. Our main tool to describe such a coexistence is the following function, considered in \cite{Jenkinson01,KQW}.

\begin{definition}\label{def:localized}
Let $\Dom(I_\varphi)=\{\int\varphi\,d\mu:\mu\in\Mf\}$. The \emph{localized entropy function} of $\varphi$ is the map $I_\varphi\colon\Dom(I_\varphi)\to[0,\infty)$ given by
$$
I_\varphi(\alpha)=\sup\Big\{h_\mu(f)\,:\,\mu\in\Mf,\ \int\varphi\,d\mu=\alpha\Big\}.
$$
An invariant measure $\mu$ with $\int\varphi\,d\mu=\alpha$ and $h_\mu(f)=I_\varphi(\alpha)$ is called an \emph{entropy maximizer at level}~$\alpha$.
\end{definition}

The function $I_\varphi$, also called the entropy spectrum of $\varphi$ \cite{HLT}, has very interesting properties, which we establish in Section \ref{S3}. Its domain is a compact interval, $I_\varphi$ is concave and the pressure function is its Legendre--Fenchel transform:
$$
P_\varphi(t)=\max\big\{I_\varphi(\alpha)+t\alpha \,:\, \alpha\in\Dom(I_\varphi)\big\}.
$$
It is  upper semi-continuous, provided the entropy map is upper semi-continuous and, in this case,  Entropy maximizers exist at every level. 
Hence a corner of $P_\varphi$ at $t_0$ is the same thing as an affine stretch of $I_\varphi$ of slope $-t_0$, namely the interval $\partial P_\varphi(t_0)$ \cite{Ro70}. The affine stretches of $I_\varphi$ play the role of the tie lines of Maxwell's construction.

\subsection{Phase separation}\label{ss:separation}

Entropy maximizers need not be ergodic. The following key concept isolates the situation in which they cannot be. As we shall see, it describes the transitions produced by our main result, and it is what distinguishes them from other constructions of phase transitions at prescribed temperatures.

\begin{definition}\label{def:separation}
Let $\varphi$ be a continuous potential. A non-degenerate interval $J=[b,c]\subset\Dom(I_\varphi)$ is a \emph{phase-separation interval} for $\varphi$ if no ergodic measure is an entropy maximizer at a level in $(b,c)$, that is,
$$
h_\mu(f)<I_\varphi\Big(\int\varphi\,d\mu\Big)\quad\text{for every } \mu\in\Mef \text{ such that } \int\varphi\,d\mu\in(b,c).
$$
\end{definition}

Observe that phase separation does not contradict the fact that $\Dom(I_\varphi)$ is an interval; instead, it means that, at each level $\alpha\in(b,c)$, maximal entropy is only achieved by measures whose ergodic components have averages outside $(b,c)$. To reach an intermediate value of $\varphi$ with maximal entropy, the system has to split into phases. Besides, there are two ways in which phase separation may appear. The first one is when there are ergodic measures with averages in $(b,c)$, but all of them carry an entropy deficit. The second one is when there is no ergodic measure at all with average in $(b,c)$, so that the set of ergodic averages of $\varphi$ has a gap. We say that $J$ is of \emph{deficit type} if every $\alpha\in J$ is the average of $\varphi$ with respect to some ergodic measure, and of \emph{gap type} if no $\alpha\in(b,c)$ is. Both types appear in meaningful examples, and they correspond to different mechanisms, as we will see in Section~\ref{ss:mechanisms}. That a phase-separation interval always produces a first-order phase transition, at the temperature given by the slope of $I_\varphi$ on $J$, is the content of Theorem~\ref{thm:separation} below.

\subsection{Phase transitions at prescribed temperatures}\label{ss:prescribed}

Our main result shows that phase transitions of phase-separation type, with a complete description of the coexisting phases, can be produced at will, at prescribed temperatures, as soon as the system contains finitely many pieces with distinct entropies and goods  isolation properties. Let us precise it now. Assume that $f$ is a continuous map and $\Lambda$is a compact, invariant and isolated set. 
For $n\ge 1$ and $\varepsilon_0>0$, define
$$
\Lambda(n,\varepsilon_0)=\{x\in X\,:\, d(f^j(x),\Lambda)<\varepsilon_0 \text{ for } 0\le j<n\},
$$
that is, $\Lambda(n,\eps)$ is  the set of points whose first $n$ iterates remain $\varepsilon_0$-close to $\Lambda$. For any set $Y\subset X$, we denote by $S(n,\varepsilon,Y)$ the maximal cardinality of an $(n,\varepsilon)$-separated subset of $Y$.

\begin{definition}\label{def:sharp}
A compact invariant set $\Lambda\subset X$ is \emph{sharply isolated} if it is isolated and, for every sufficiently small $\varepsilon_1>0$, there are $\varepsilon_0>0$, $C\ge1$ and $D\ge0$ such that
$$
S\big(n,\varepsilon_1,\Lambda(n,\varepsilon_0)\big)\le C\,n^D e^{n\,\htop(f|_\Lambda)}\quad\text{for every } n\ge1.
$$
\end{definition}

Roughly speaking, $\Lambda$ is sharply isolated when the orbit segments that shadow $\Lambda$ for a long time are, up to a polynomial factor, not more numerous than those of $\Lambda$ itself. The neighbourhood of $\Lambda$ adds no exponential complexity, and the complexity of $\Lambda$ is exactly exponential.  Notice that this is a requirement on the pieces and not on the ambient dynamics. In Section  \ref{S6} we will see that those sets appear often on systems carrying some form of hyperbolicity. Our first main result is as follows:

\begin{mainthm}\label{thm:main}
Let $f\colon X\to X$ be an entropy-expansive Lipschitz map of a compact metric space. Let $\Lambda_1,\dots,\Lambda_{n+1}\subset X$ be pairwise disjoint sharply isolated sets with
$$
h_1>h_2>\dots>h_{n+1}>0,\qquad\text{where } h_i:=\htop(f|_{\Lambda_i}).
$$
For every $0<\beta_0<\beta_1<\dots<\beta_n$, there exist a continuous potential $\varphi\colon X\to\R$ and numbers $$0=c_1<c_2<\dots<c_{n+1}=\max\varphi, \text{ with } \varphi|_{\Lambda_i}\equiv c_i,$$ such that the following holds.
\begin{enumerate}[label=\textup{(\arabic*)}]
\item For every $\beta\ge\beta_0$,
$$
P_\varphi(\beta)=\max_{1\le i\le n+1}\{h_i+\beta c_i\}.
$$
In particular, on $(\beta_0,\infty)$ the potential $\varphi$ has first-order phase transitions exactly at $\beta_1,\dots,\beta_n$, and $P_\varphi$ is piecewise affine.
\item  Denote  $\beta_{n+1}=\infty$. If $\beta_{i-1}\leq\beta<\beta_i$  and $\beta\neq \be_i$, for $i=1,...,n$, the equilibrium states of $\beta\varphi$ are the measures of maximal entropy of $f|_{\Lambda_i}$. At $\beta=\beta_i$, they are the convex combinations of measures of maximal entropy of $f|_{\Lambda_i}$ and of $f|_{\Lambda_{i+1}}$. In particular, the equilibrium states of $\beta\varphi$ do not depend on $\beta>\beta_n$.
\item For $1\le i\le n$, the interval $[c_i,c_{i+1}]$ is a phase-separation interval for $\varphi$, on which $I_\varphi$ is affine with slope $-\beta_i$. If moreover $\Mef$ is connected,  these intervals are of deficit type.
\end{enumerate}
\end{mainthm}

In particular, if each $f|_{\Lambda_i}$ has a unique measure of maximal entropy, then exactly two pure phases coexist at each $\beta_i$ and $\beta\varphi$ has a unique equilibrium state for every other $\beta\ge\beta_0$.

Let us spend some words on Theorem~\ref{thm:main}. The Lipchitz assumption plays a crucial in the construction of the potential $\varphi$ Item (1) says that, on $[\beta_0,\infty)$, the pressure function is the upper envelope of $n+1$ affine functions, one for each piece, and that the transition temperatures are completely free.  Thus Theorem~\ref{thm:main} realizes, at prescribed temperatures, a cascade of first-order transitions with latent heat, each one from a phase of higher entropy to a phase of lower entropy, of the kind exhibited by the planar Potts model with more than four states \cite{DGHMT21}. The last of them is a freezing phase transition in the sense of \cite{BruinLeplaideur15} (see also \cite{CKQ25,Hedges}).

Theorem~\ref{thm:main} should be compared with the realization results available in the symbolic setting and, more recently, beyond it. Kucherenko, Quas and Wolf \cite{KQW} built, on the full shift on two symbols, continuous potentials whose phase transitions occur exactly at any prescribed countable set of temperatures, and Kucherenko and Quas \cite{KQ} realized every convex, Lipschitz and asymptotically linear function satisfying the natural constraints on its supporting lines as the pressure function of a continuous potential on a half-line $[a,\infty)$, $a>0$. Recently, Hou, Lin and Tian \cite{HLT} realized every nonnegative, concave and upper semicontinuous function whose maximum, equal to the topological entropy, is attained at a single point, as the entropy spectrum of a potential on a transitive subshift of finite type. They also realized pressure functions on the whole real line under global assumptions, which include the uniqueness of equilibrium states for Lipschitz potentials and a saturation property, and which are satisfied, for instance, by transitive Anosov diffeomorphisms. Theorem~\ref{thm:main} differs from these results in two aspects.
\begin{enumerate}
    \item The hypotheses are local. Indeed,  they concern finitely many pieces which can be freely chosen and nothing is assumed on the ambient dynamicsbeyond the Lipschitz condition and entropy-expansiveness Neither transitivity, specification or uniqueness of equilibrium states for regular potentials is required. 
    \item It controls the nature of the transitions, and not only their location. The pure phases coexisting at $\beta_i$ are the measures of maximal entropy of $\Lambda_i$ and of $\Lambda_{i+1}$, and no pure phase carries an intermediate value of $\varphi$. This is not the case in the constructions of \cite{HLT}, where every level of the entropy spectrum is attained by an ergodic measure, so that the corners of the pressure functions carry a continuum of pure phases. 
    \end{enumerate}
   Let us also recall that, by Israel's theorem \cite{Israel79}, potentials with many equilibrium states are dense among continuous potentials, and that every ergodic measure of a system with upper semicontinuous entropy is a freezing state of some continuous potential \cite{Hedges}. These results, however, give no control on the number, the location or the nature of the transitions. 
   
   The locality of the hypotheses deserves some further words. In \cite{ABR26}, the authors gave a simple topological criterion which yields H\"older potentials with phase transitions. That criterion applies when the system is not chain transitive, and is therefore silent precisely when this condition fails, as in many of the examples that motivate the theory. Theorem~\ref{thm:main} covers both situations. When $f$ already has phase transitions for H\"older potentials, it adds to them phase transitions of phase-separation type at any prescribed temperatures. At the other extreme, it applies to uniformly hyperbolic systems, where it is sharp from the point of view of regularity. Indeed, for a transitive Anosov diffeomorphism every H\"older potential has a unique equilibrium state and a real-analytic pressure function \cite{Bo75,Ru78}, so that no potential with the properties of Theorem~\ref{thm:main} can be H\"older continuous. The potential we construct is constant on each $\Lambda_i$ and has a modulus of continuity of order $\log\log(1/r)/\log(1/r)$.  This is reminiscent of the long-range one-dimensional Ising models of Dyson \cite{Dyson69}, whose interactions lie just beyond the corresponding summability threshold. This flexibility should also be contrasted with the rigidity of ferromagnetic models, in which the location of phase transitions is severely constrained. By the Lee--Yang theorem \cite{LeeYang52}, the free energy of a ferromagnetic Ising model is analytic in the external field away from zero.

\subsection{Phase separation forces phase transitions}\label{ss:criterion}

The transitions of Theorem~\ref{thm:main} are of phase-separation type by construction, and our next result shows that this is not an accident of the construction. The localized entropy function has a strong influence on the pressure function. Hereafter $\partial P(t_0)$ denotes de sub-differential of $P$ at the point $t_0$.
\begin{mainthm}\label{thm:separation}
Let $f\colon X\to X$ be a continuous map of a compact metric space whose entropy map is upper semicontinuous, let $\varphi$ be a continuous potential and let $J=[b,c]\subset\Dom(I_\varphi)$, with $b<c$. The following statements are equivalent:
\begin{enumerate}[label=\textup{(\arabic*)}]
\item $J$ is a phase-separation interval for $\varphi$;
\item there is $t_0\in\R$ such that $J\subset\partial P_\varphi(t_0)$ and no pure phase of $t_0\varphi$ has its average of $\varphi$ in $(b,c)$.
\end{enumerate}
In this case $I_\varphi$ is affine on $J$, $t_0=-\frac{I_\varphi(c)-I_\varphi(b)}{c-b}$, and $\varphi$ has a first-order phase transition at $t_0$. More precisely, $t_0\varphi$ has pure phases $\mu^-$ and $\mu^+$ with
$$
\int\varphi\,d\mu^-\le b<c\le\int\varphi\,d\mu^+,
$$
and every equilibrium state of $t_0\varphi$ whose average of $\varphi$ lies in $(b,c)$ is a non-trivial mixture of pure phases.
\end{mainthm}

Let us spend some words on the previous theorem. The implication (1)$\Rightarrow$(2) is an abstract criterion for the existence of phase transitions. It only involves the measures with a prescribed average of $\varphi$, it can be checked on ergodic measures alone, and it requires neither hyperbolicity nor specification nor a symbolic model; in Section~6 we use it to detect phase transitions in examples in which the pressure function is not computed explicitly. The idea behind the proof is to profit from the concavity of the localized entropy function, and from the affinity of the entropy along ergodic decompositions, to infer a rigid nature to the pressure function. At an intermediate level, the entropy of a maximizer is the average of the entropies of its ergodic components, which live at levels outside $(b,c)$, and Jensen's inequality then leaves no room for strict concavity. We then characterize the subdifferentials of pressure functions in terms of equilibrium states (Corollary \ref{cor:subdiff}), and show that the affine stretch produces a corner at which pure phases sit only at the extremes. Another important characteristic of our methodology is that it does not distinguish between the non-invertible and invertible cases, so that the same arguments and results apply verbatim when $f$ is a homeomorphism.

That corners of $P_\varphi$ correspond to affine stretches of $I_\varphi$ is classical convex duality \cite{Ro70,Jenkinson01}. What Theorem~\ref{thm:separation} adds is the role of ergodicity: it singles out, among all first-order phase transitions, those of \emph{phase-separation type}, at which no pure phase carries an intermediate value of the order parameter. By item (3) of Theorem~\ref{thm:main}, all the transitions produced there are of this type. Not every first-order phase transition is. In the constructions of \cite{HLT}, for instance, every level is attained by an ergodic entropy maximizer, so that the corners of the pressure functions obtained there carry a continuum of pure phases, one for each point of the subdifferential. Theorem~\ref{thm:separation} thus provides an invariant which distinguishes these two kinds of first-order phase transitions. 

The proof of Theorem~\ref{thm:separation} only uses the upper semicontinuity of the entropy, its affinity along ergodic decompositions and convex duality. It therefore applies verbatim to pressures relative to a reference potential and to continuous actions of countable amenable groups. For the nearest-neighbour Ising model on $\Z^d$ below the critical temperature, take the Ising interaction as reference potential and the spin at the origin as $\varphi$. Then $[-m^*,m^*]$, where $m^*$ is the spontaneous magnetization, is a phase-separation interval in this relative sense, by the results of Aizenman, Higuchi and Bodineau quoted above, and Theorem~\ref{thm:separation} returns the corner of the pressure at zero external field. In that example phase separation is the deep part of the picture, and the corner is the easy one. In several dynamical situations phase separation is what one is able to verify, and Theorem~\ref{thm:separation} converts it into a phase transition.

\subsection{Two mechanisms of phase separation}\label{ss:mechanisms}

We finally come back to the two types of phase separation, which are of a different nature.

\begin{mainthm}\label{thm:mechanisms}
Let $f\colon X\to X$ be a continuous map of a compact metric space whose entropy map is upper semicontinuous.
\begin{enumerate}[label=\textup{(\arabic*)}]
\item If some continuous potential admits a phase-separation interval of gap type, then $\Mef$ is disconnected. Consequently, if $\Mef$ is connected, in particular if the ergodic measures are dense in $\Mf$, then every phase-separation interval of every continuous potential is of deficit type.
\item There exist a transitive subshift $X$ of positive entropy and a locally constant potential $\varphi$ on $X$ such that $[0,1]$ is a phase-separation interval of gap type for $\varphi$. In particular, $\varphi$ has a first-order phase transition.
\end{enumerate}
\end{mainthm}

Let us spend some words on Theorem~\ref{thm:mechanisms}. Phase separation of gap type is a feature of the system. By item (1), it can only occur when the ergodic measures do not form a connected set, and then the potential may be as regular as one wishes. In item (2) it is locally constant, and there is no contradiction with Bowen's uniqueness theorem, since $X$ does not have the specification property. The subshift in (2) is transitive, hence chain transitive, so that it lies outside the scope of the topological criterion of \cite{ABR26}. The phase transition found by D\'iaz, Gelfert and Rams \cite{DGR11} for the geometric potential of certain step skew products is also of gap type. Indeed, it originates in a gap in the set of central Lyapunov exponents of ergodic measures, and we recover it from Theorem~\ref{thm:separation} in Section \ref{S6:DGR}. Phase separation of deficit type, on the contrary, is the only possibility when the ergodic measures are dense, which is the case of systems with the specification property. The system may then be uniformly hyperbolic, the obstruction is pushed into the potential and, for transitive hyperbolic systems, the potential is necessarily non-H\"older. Theorem~\ref{thm:main} shows that this is the only price to pay.

\subsection{Applications}
The hypotheses of Theorem~\ref{thm:main} are met as soon as the system carries a horseshoe. Given a hyperbolic periodic point with a transverse homoclinic intersection, the Smale--Birkhoff theorem provides locally maximal hyperbolic sets near the homoclinic orbit, and we show in Section \ref{S6} how to extract from them any finite number of pairwise disjoint locally maximal hyperbolic sets with distinct positive entropies. These sets are sharply isolated, by the shadowing lemma and the existence of Markov partitions. We thus obtain the following consequence.

\begin{mainclly}\label{cor:horseshoe}
Let $f$ be a $C^1$ diffeomorphism of a compact manifold. Assume that $f$ is entropy-expansive and has a hyperbolic periodic point with a transverse homoclinic intersection. Then, for every $n\ge1$ and every $0<\beta_0<\beta_1<\dots<\beta_n$, there is a continuous potential satisfying  Theorem~\ref{thm:main}, where $\Lambda_1,\dots,\Lambda_{n+1}$ are locally maximal hyperbolic sets. This applies, in particular, to
\begin{enumerate}[label=\textup{(\alph*)}]
\item Anosov diffeomorphisms; in the transitive case, the phase-separation intervals are of deficit type, and the potential cannot be chosen H\"older continuous;
\item partially hyperbolic diffeomorphisms whose centre bundle splits into one-dimensional dominated subbundles, if  they have a hyperbolic periodic point with a transverse homoclinic intersection.
\end{enumerate}
The same conclusions hold for subshifts of finite type with positive entropy, $\beta$-shifts and $S$-gap shifts with $\#S\ge2$. In this case the pieces can be taken to be transitive subshifts of finite type, so that exactly two pure phases coexist at each $\beta_i$.
\end{mainclly}

Some care is needed in the smooth setting, since entropy-expansiveness is a global assumption. By a theorem of Katok \cite{Katok80}, every $C^{1+\alpha}$ surface diffeomorphism with positive entropy has horseshoes, but such diffeomorphisms need not be entropy-expansive, and Theorem~\ref{thm:main} does not apply directly to them. For $C^1$ surface diffeomorphisms, Bomfim and Varandas \cite{BV24} proved that phase transitions for geometric-type potentials are $C^1$-generic among non-Anosov diffeomorphisms. Corollary~\ref{cor:horseshoe} covers Anosov diffeomorphisms as well, at the price of working with continuous potentials, which is unavoidable. At the opposite extreme, some isolation cannot be dispensed with in our construction. Indeed, a minimal system does not contain two disjoint closed invariant sets, whatever its entropy, and uniquely ergodic systems have no phase transitions at all, since their pressure functions are affine.

\subsection{Organization of the paper}\label{ss:organization}

In Section \ref{section_prelim} we recall the basic notions of ergodic theory and convex analysis used throughout the paper. In Section \ref{S3} we characterize the subdifferentials of pressure functions in terms of equilibrium states. Section \ref{Sec:proofthmB} is devoted to the localized entropy function and to the proof of Theorem~\ref{thm:separation}. In Section \ref{S5} we construct the potentials of Theorem~\ref{thm:main}. Section \ref{S6} contains the applications: the horseshoe criterion of Corollary~\ref{cor:horseshoe}, the symbolic examples and Theorem~\ref{thm:mechanisms}.

\section{Preliminaries}\label{section_prelim}

\subsection{Elementary concepts in dynamical systems}

Throughout this work $X$ denotes  a compact metric space and $f:X\to X$ a continuous map. Since almost all of our results do not distinguish between the invertible and the non-invertible scenario, we shall not assume invertibility in during this text, unless otherwise stated, and in the invertible case we will assume that $f$ is a homeomorphism. Recall that a full orbit of $f$ is a sequence
$(x_k)_{k\in\mathbb{Z}}$ with $f(x_k)=x_{k+1}$ for every $k$. We say that a compact invariant set $\Lambda\subset X$ is \emph{ isolated } if
there is $r>0$ such that every full orbit satisfying $d(x_k,\Lambda)<r$ for every $k\in\mathbb{Z}$ is contained in $\Lambda$. If $f$ is a homeomorphism, this is the usual definition.
A point $x\in X$ is periodic if there is $n>0$ such that $f^n(x) = x$. The minimal such  $n$ is called the period of $x$ and  denote by $\pi(x)$.  We say that $f$ is topologically transitive if for any pair of non-empty open sets there is $n>0$ such that $f^{-1}(U)\cap V\neq \emptyset$, equivalently, if there is $x\in X$ whose orbit is dense on $X$. We say that a subset $K$ is invariant if $f(K)\subset K$.  Recall that a closed and invariant subset $\Lambda \subset X$ is topologically transitive if it has a dense orbit, i.e, $\Lambda = \omega_f(x)$ for some $x \in \Lambda$. 

Next, we recall the concept of  topological entropy.  Fix a subset  $N\subset X $ and $\varepsilon, n>0$. A subset set $K\subset N$ is called a  \textit{$n$-$\varepsilon$-separated} subset of $N$ if for any pair of distinct points $x,y\subset K$ there is some $0\leq n_0\leq n$ such that $$d(f^{n_0}(x),f^{n_0}(y))>\varepsilon.$$ 
Let $S(n,\varepsilon, N)$ denotes the maximal cardinality of a $n$-$\varepsilon$-separated subset of $N$.  
It is easy to see that  $S(n,\varepsilon,N)$  is finite due to the compactness of $X$.
 Denote $$h(f,N,\eps)=\limsup\limits_{n\to\infty}\frac{1}{n}\log(S(n,\varepsilon, N)).$$

    We define the \textit{topological entropy} of $f$ on $N$ as the number  $$h(f,N)=\lim\limits_{\varepsilon\to 0}h(f,N,\eps).$$
    The topological entropy of $f$ is defined as the number $$h(f)=h(f,X). $$
it is  well-known that $h(f^n)=nh(f)$, for every $n>0$. Next let us recall the concept of entropy-expansiveness.
   We say that $f$ is entropy-expansive if there is $e>0$ such that $h(f,B^{\infty}_e(x))=0$ for every
$x\in X$, where $$B^{\infty}_e(x)=\{y\in X:d(f^k(x),f^k(y))\leq e\text{ for every }k\geq0\}.$$ In the case $f$ is a homeomorphism, we consider 
 $$B^{\infty}_e(x)=\{y\in X:d(f^k(x),f^k(y))\leq e\text{ for every }k\in \Z\}.$$

\subsection{Ergodic Theory and Metric Entropy}

Next, we shall recall some well-known concepts from ergodic theory. A borealian probability $\mu$ on $X$ is {\it $f$-invariant}  if $\mu(A)=\mu(f^{-1}(A))$, for every measureable set $A$. We say that an $f$-invariant measure $\mu$ is {\it ergodic} if one has $\mu(A)\cdot\mu(A^c)=0$ for every $f$-invariant set. We denote by $\SM(X)$, $\SM_f(X)$ and $\SM_f^e(X)$ the sets of probability measures of $M$, invariant measures of $f$  and ergodic measures of $f$, respectively. The space of $\SM(X)$ can be made a compact metrizable space by endowing it with the weak*-topology. In this case,  we have $$\mu_n\to \mu \textrm{ if, and only if, } \int\varphi d\mu_n\to \int\varphi d\mu, \forall\varphi\in \SC(X,\R).$$ 
Notice that, by definition,  the map $\mu\to \int \varphi d\mu$ is continuous in $\SM(X)$. The celebrated Krylov–Bogolyubov's Theorem states that $\SM_f(M)$ is non-empty, whenever $f$ is a continuous map. In addition, by the Ergodic Decomposition Theorem the set $\SM_f^e(X)$ is also non-empty. 

For each $x\in M$, define the $n$-th empirical measure of $x$ as 
$$\SE_n(x)=\frac{1}{n}\sum_{j=0}^{n-1}\delta_{f^j(x)},$$
where $\delta_y$ denotes the Dirac's measure at $y$. We say that $x$ is a {\it generic point of $\mu\in \SM_f(X)$}, if $\SE_n(x)\to \mu.$

 Let $\SP$ be a finite measurable partition of $X$. For any $n>0$, we denote $$\mathcal{P}_n=\mathcal{P}\vee f^{-1}(\mathcal{P})\vee\cdots\vee f^{n-1}(\mathcal{P}).$$
The metric entropy of $\SP$ is defined as: $$ h_{\mu}(f,\mathcal{P})=-\lim_{n\to\infty}\frac{1}{n}\sum_{P\in\mathcal{P}_n}\mu(P)\log\mu(P).$$
Finally,  the \textit{metric entropy} of $f$ with respect to $\mu$ is given by 
\begin{displaymath}
    h_{\mu}(f)=\sup\lbrace h_{\mu}(f,\mathcal{P}): \mathcal{P}\text{ is a finite partition}\rbrace, 
\end{displaymath}
The metric and topological entropies of $f$ are then linked by the celebrated variational principle:
For any continuous map $f:M\to M$, it holds
$$h(f)=\sup\{h_{\mu}(f); \mu\in \SM_f(X)\}=\sup\{h_{\mu}(f); \mu\in \SM_f^e(X)\}.$$

\subsection{Convex analysis toolbox}

Here, we introduce the convex analysis tools necessary for our study of phase transitions in dynamical systems. In our context, the space of invariant measures $M_f(X)$ plays a fundamental role. This space under the weak* topology is a closed convex subset of the space of probability measures on $X$. The extreme points of the convex set $M_f(X)$ are precisely the ergodic measures $M^e_f(X)$. The beautiful Ergodic Decomposition Theorem tells us that every invariant measure can be expressed as a convex  combination of ergodic measures.  An important feature of the metric entropy function $$\mu\in \Mf \mapsto h_\mu(f)$$ is that it is a concave map, that is, for any $\mu_1, \mu_2 \in M_f(X)$ and $\lambda \in [0,1]$,
$$
h_{\lambda\mu_1 + (1-\lambda)\mu_2}(f) \geq \lambda h_{\mu_1}(f) + (1-\lambda)h_{\mu_2}(f).
$$
This property is crucial in order to obtain the phase transition. It is a well known fact that convex/concave functions are continuous in the interior of any interval contained on its domain. Besides, if it is also lower/upper semi-continuous, we have that it is continuous on the whole interval.  The next two classical results will be useful to our analysis.

\begin{proposition}[Jensen's Inequality for Concave Functions]
Let $(\Omega, \mathcal{F}, \xi)$ be a probability measure space and let $\psi: \Omega \to \mathbb{R}$ be a $\xi$-integrable function. If $J: I \to \mathbb{R}$ is a concave and upper semicontinuous function defined on an interval $I \subset \mathbb{R}$ containing the image of $\psi$, then
$$
J\left( \int_\Omega \psi \, d\xi \right) \geq \int_\Omega J(\psi) \, d\xi.
$$
\end{proposition}

\section{Pressure and Localized Entropy}\label{S3}

In this section, we will transpose the pressure function into the setting of sub-differentials and relate it to the localized entropy function. This translation allows one to apply the theory of sub-differentials to explore pressure functions, resulting in a powerful tool for studying the thermodynamical formalism. In particular, it will later be one of the main tools in our proof of Theorem \ref{thm:separation}. During this whole section we assume that the entropy function $\mu \ \mapsto h_\mu(f) $ is upper semi-continuous and that $\varphi$ is a continuous potential. Thought the remaining of the paper, we will always consider pressure and localized entropy functions of fixed potentials $\varphi$, so there will be no confusion between the considered potentials. Thus, in order to simplify the writing we shall omit the subscript from $I_{\varphi}$ and $P_{\varphi}$ and write these functions as $I$ and $P$ respectively.

\subsection{Characterizing pressure via sub-differentials} 
Sub-differentials extend the notion of the derivative to convex functions that need not be differentiable everywhere. Its importance stems from characterizing minimizers of convex functions even without smoothness, which makes the sub-differential a fundamental tool in convex and non-smooth optimization. 

\begin{definition}
Let $g: \mathbb{R} \to \mathbb{R}$ be a convex function. The sub-differential of $g$ at $t_0$ is the set
$$
\partial g(t_0) = \{ a \in \mathbb{R} : g(t) \geq g(t_0) + a(t - t_0) \ \forall t \in \mathbb{R} \}
$$
\end{definition}

Observe that, at a point $x_0$, the sub-differential is defined the set of slopes of all supporting lines to the graph of $f$, which reduces to $\{f'(x_0)\}$ when $f$ is differentiable. Moreover, for a convex function $g\colon\mathbb{R}\to\mathbb{R}$, the one-sided derivatives $g'_-(t_0)\le g'_+(t_0)$ exist at every point, and the sub-differential is characterizes as the compact interval
they determine:
\begin{equation}\label{eq:subdiff-1d}
\partial g(t_0)=\big[g'_-(t_0),\,g'_+(t_0)\big].
\end{equation}
For a given subset of $V\subset\R^n$, we denote the convex and the closed convex hulls of $V$ by $\text{co}(V)$ and $\overline{\text{co}}(V)$, respectively.  For any compact and convex subset $\SM\subset \SM_f(X)$, we define $$P_{\mathcal{M}}(t) = \sup_{\mu \in \mathcal{M}} \left\{ h_\mu(f) + t \int \varphi  d\mu \right\}$$  and  $$\mathcal{M}_{\mathrm{max}}(t_0) = \{ \mu \in \mathcal{M} : h_\mu(f) + t_0 \int \varphi  d\mu = P_{\mathcal{M}}(t_0) \}.$$

The main result of this section is the following characterization for the pressure functions. 

\begin{theorem}\label{thm:subdiff}
Let $\mathcal{M}\subset\mathcal{M}_f(X)$ be a non-empty compact set, $\varphi$ be a continuous potential and assume that the
entropy function is upper semi-continuous. For every $t_0\in\mathbb{R}$,
the set $\mathcal{M}_{\max}(t_0)$ is non-empty and compact, and
$$
P'_{\mathcal{M}}(t_0^+)=\max\Big\{\int\varphi\,d\mu:\mu\in\mathcal{M}_{\max}(t_0)\Big\},
\qquad
P'_{\mathcal{M}}(t_0^-)=\min\Big\{\int\varphi\,d\mu:\mu\in\mathcal{M}_{\max}(t_0)\Big\}.
$$
Consequently,
$$
\partial P_{\mathcal{M}}(t_0)
=\overline{\operatorname{co}}\Big\{\int\varphi\,d\mu:\mu\in\mathcal{M}_{\max}(t_0)\Big\}
=\Big[\min_{\mu\in\mathcal{M}_{\max}(t_0)}\int\varphi\,d\mu,\ \max_{\mu\in\mathcal{M}_{\max}(t_0)}\int\varphi\,d\mu\Big].
$$
\end{theorem}

\begin{proof}
To begin with, we observe that the upper semi-continuity of the entropy function implies that the function $$\mu\in \Mf\mapsto h_\mu(f)+t\int\varphi\,d\mu$$ is also upper semi-continuous. Since $\SM$ is
 a compact set, the supremum defining $P_{\mathcal{M}}(t)$ is finite and and realized by some measure. Consequently,
$\mathcal{M}_{\max}(t)$ is a compact and non-empty set. Moreover, $P_{\mathcal{M}}$ is a convex function, because it is defined as a supremum of affine functions of $t$. Consequently, its one-sided derivatives exist everywhere. 
Let us denote 
$$M^+=\max\left\{\int\varphi\,d\mu:\mu\in\mathcal{M}_{\max}(t_0)\right\}.$$
Notice that the maximum is attained due the compactness  of $\mathcal{M}_{\max}(t_0)$ and the continuity of the map $\mu\mapsto\int\varphi\,d\mu$.

We first assume $\mu\in\mathcal{M}_{\max}(t_0)$ and
$t>t_0$. In this case
$$
P_{\mathcal{M}}(t)-P_{\mathcal{M}}(t_0)\ge
\Big(h_\mu(f)+t\int\varphi\,d\mu\Big)-\Big(h_\mu(f)+t_0\int\varphi\,d\mu\Big)
=(t-t_0)\int\varphi\,d\mu .
$$
Dividing by $t-t_0$, letting $t\to t_0^+$ and taking the maximum over $\mu$ gives we obtain $$P'_{\mathcal{M}}(t_0^+)\ge M^+.$$ 
Let us show the reverse inequality.  Let $t_n>t_0$ be a sequence satisfying  $t_n\to t_0$. Choose
$\mu_n\in\mathcal{M}_{\max}(t_n)$ and notice that it holds $$P_{\mathcal{M}}(t_0)\ge h_{\mu_n}(f)+t_0\int\varphi\,d\mu_n.$$
Thus, we obtain
$$
\frac{P_{\mathcal{M}}(t_n)-P_{\mathcal{M}}(t_0)}{t_n-t_0}\le\int\varphi\,d\mu_n .
$$
By the compactness of $\SM$, assume that $\mu_n\to\nu\in\mathcal{M}$. The upper
semi-continuity of the map $P_{\mathcal{M}}$ now gives
$$
h_\nu(f)+t_0\int\varphi\,d\nu\ \ge\ \limsup_{n\to\infty}\Big(h_{\mu_n}(f)+t_n\int\varphi\,d\mu_n\Big)
=\lim_{n\to\infty}P_{\mathcal{M}}(t_n)\ge P_{\mathcal{M}}(t_0).
$$
Therefore,  $\nu\in\mathcal{M}_{\max}(t_0)$ and  we obtain $$P'_{\mathcal{M}}(t_0^+)\le\int\varphi\,d\nu\le M^+.$$
This gives $$
P'_{\mathcal{M}}(t_0^+)=\max\Big\{\int\varphi\,d\mu:\mu\in\mathcal{M}_{\max}(t_0)\Big\}.$$

The proof of the equality $$P'_{\mathcal{M}}(t_0^-)=\min\Big\{\int\varphi\,d\mu:\mu\in\mathcal{M}_{\max}(t_0)\Big\}
$$
 follows a completely analogous argument, but now taking $t_n<t_0$ such that $t_n\to t_0$ and observing that the division by $t_0-t_n$ now reverts the inequalities. 

The last assertion follows from \eqref{eq:subdiff-1d}, since the closed convex hull of a compact subset of $\mathbb{R}$ is the
interval between its minimum and its maximum.
\end{proof}

\begin{corollary}\label{cor:subdiff}
Assume that the entropy map is upper semicontinuous and let $\varphi\colon X\to\mathbb{R}$ be
continuous. Then, for every $t\in\mathbb{R}$, $\partial P(t)$ is the set of averages
$\int\varphi\,d\mu$ of the equilibrium states $\mu$ of $t\varphi$. In particular, $\varphi$ has a
first-order phase transition at $t$ if and only if $t\varphi$ has two ergodic equilibrium states
with distinct averages of $\varphi$.
\end{corollary}

\begin{proof}
Consider $\mathcal{M}=\mathcal{M}_f(X)$. By Theorem \ref{thm:subdiff}, the set of equilibrium
states of $t\varphi$ is then $\mathcal{M}_{\max}(t)$, which is convex, so its image under the
linear map $\mu\mapsto\int\varphi\,d\mu$ is already an interval. For the last assertion, recall
that the equilibrium states form a compact face of $\mathcal{M}_f(X)$ \cite{Walters82}. A
continuous linear functional attains its minimum and its maximum on it at extreme points,
which are ergodic measures.
\end{proof}

\subsection{Writing the pressure function in terms of the localized entropy function}  
After relating the pressure function to the theory sub-differentials, in this section we will see how to represent the pressure function of a potential in terms of its localized entropy function.   Denote $$\alpha_{\min} = \inf \left\{ \int \varphi \, d\mu : \mu \in \SM_f(X) \right\} \textrm{ and } \alpha_{\max} = \sup \left\{ \int \varphi \, d\mu : \mu \in \SM_f(X) \right\}.$$
Since the map   $\mu \mapsto \int \varphi \, d\mu$ is continuous, the compactness and convexity of the set $\SM_f(X)$ give  $$\left\{\int \varphi \, d\mu : \mu \in \SM_f(X)\right\}=[\alpha_{\min}, \alpha_{\max}].$$ In particular the function $I(\alpha)$ is define on the interval  $[\alpha_{\min},\alpha_{\max}]$. On  the other hand, by the convexity of $\SM_f(X)$ and the concavity of the entropy function, we have
$$
h_{\lambda \mu_1 + (1-\lambda) \mu_2}(f) \geq \lambda h_{\mu_1}(f) + (1-\lambda) h_{\mu_2}(f).
$$
The following lemma was proved in \cite{KQW}
\begin{lemma}\label{lemma:concaveI}
The function $I$ is \text{concave and upper semi-continuous} on $[\alpha_{\min}, \alpha_{\max}]$.
\end{lemma}

 Observe that $I(\alpha)$ is continuous in the interior of $[\alpha_{\min}, \alpha_{\max}]$, because it is concave and it is easy to see that the upper semi-continuity gives an entropy maximizer at every level $\alpha\in [\alpha_{min},\alpha_{max}]$. The next lemma gives a characterization of the pressure function in terms of the function $I$.

\begin{lemma}\label{lemma_charach_interval}
For every $t\in \R$, it holds:
$$
P(t) = \max\left\{ I(\alpha) + t \alpha ; \alpha \in [\alpha_{\min}, \alpha_{\max}]\right\}
$$
\end{lemma}

\begin{proof}
By definition, the pressure is given by
$$
P(t) = \sup \left\{ h_\mu(f) + t \int \varphi \, d\mu; \mu \in \SM_f(X) \right\}
$$

For any invariant measure $\mu$, let $\alpha = \int \varphi \, d\mu$. Then, by the definition of $I(\alpha)$, we have
$$
h_\mu(f) \leq I(\alpha)
$$

Therefore,
$$
h_\mu(f) + t \int \varphi \, d\mu \leq I(\alpha) + t \alpha
$$

Since this holds for every $\mu \in \SM_f(X)$, taking the supremum over $\mu$, we obtain
$$
P(t) \leq \sup\left\{ I(\alpha) + t \alpha ; \alpha \in [\alpha_{\min}, \alpha_{\max}]\right\}
$$
On the other hand, $I$ is upper semi-continuous and hence $I$ admits an entropy maximizer $\mu_{\alpha}$,  for each $\alpha\in [\alpha_{min},\alpha_{max}]$. For such a $\mu_{\alpha}$ we have 
$$I(\alpha)+t\alpha= h_{\mu_{\al}}(f)+t\int \varphi d\mu_\al\leq P(t).$$
The upper semi-continuity of $I_{\alpha}$ now gives that the map $\mu\to I(\alpha)+t\alpha$ is upper semi-continuous on the interval $Dom(I)$ and hence the supremum is attained. This gives  
$$
P(t) = \max\left\{ I(\alpha) + t \alpha ; \alpha \in [\alpha_{\min}, \alpha_{\max}]\right\}
$$

\end{proof}

\section{Affinity of the Pressure Function and Proof of Theorem \ref{thm:separation}}\label{Sec:proofthmB}

Our main goal in this section is to prove Theorem \ref{thm:separation}. To achieve our goal, we will apply a convex analysis approach to the space of invariant measures and the entropy function. To the remainder of this section,  \( f: X\to X \) denotes a continuous map on a compact metric space $X$.

\subsection{Affinity of the Pressure Function}
Now, we are going to prove a crucial lemma for the proof of Theorem \ref{thm:separation}. Precisely, we will see that for a given potential satisfying the assumptions of the Theorem, the pressure function must be very rigid within the gap interval, i.e., it must assume an affine form.

\begin{lemma}\label{lemma_affine_map}
Let $f: X \to X$ be a continuous map on a compact metric space so that the entropy function $\mu \in \SM_f(X) \mapsto h_\mu(f)$ is upper semi-continuous and let $\varphi$ be a continuous potential.  If $\varphi$ has phase separation interval $J$, then $I$ is an affine function on $J$. 
\end{lemma}

\begin{proof}

The proof goes by contradiction. Denote $$J=[b,c], t_0 = -\frac{I(c) - I(b)}{c - b}$$
and assume $I(\alpha)$ is not affine on $J$. By Lemma \ref{lemma:concaveI}, $I$ is concave on $[\alpha_{\min}, \alpha_{\max}]$ and hence 
$$I(\alpha)\geq I(b) -t_0(\alpha-b), \text{ for every } \alpha\in J.$$
Observe that $t_0$ is well-defined, since $J$ is non-trivial. Since $I$ is not affine, there exists $\alpha_0 \in J$ such that
\begin{equation}\label{nonafinity}
I(\alpha_0) > I(b) - t_0 (\alpha_0 - b).
\end{equation}
 By the definition of $t_0$ a straightforward computation gives 
\begin{equation}\label{lemmaconcaveeq1}
P_0:=I(b) + t_0 b = I(c) + t_0 c.
\end{equation}
By \eqref{nonafinity} and \eqref{lemmaconcaveeq1} we get 
\begin{equation}\label{concaveq2}
I(\alpha_0) + t_0 \alpha_0 > P_0.
\end{equation}

 Recall that, by the definition of topological pressure, one has 
$$
P(t_0) = \sup \left\{ h_\mu(f) + t_0 \int \varphi \, d\mu : \mu \in \SM_f(X) \right\} \geq I(\alpha_0) + t_0 \alpha_0 > P_0
$$
and hence $P(t_0) > P_0$.

To obtain the contradiction, we will show  $P(t_0) \leq P_0$. For this sake, Observe that the function $$\mu \mapsto h_\mu(f) + t_0 \int \varphi \, d\mu$$ is upper semi-continuous. By the variational principle there is  $\mu_n$  a sequence of ergodic measures satisfying  $$h_{\mu_n}(f) + t_0 \int \varphi \, d\mu_n \to P(t_0).$$
 The compactness of $\SM_f(X)$ allows us to  assume  $\mu_n\to \mu$ weak*- topology.  Hence,  
\begin{equation}\label{affineeqstate}    
\alpha_n:=\int \varphi d\mu_n \to  \int \varphi \, d\mu =\alpha^*  \textrm{ and } h_{\mu}(f)+t_0\alpha^*= P(t_0).
\end{equation}
Observe that $\alpha_n\in [\alpha_{\min}, \alpha_{\max}]$.
Next, we shall split the proof into three cases $\alpha^*$.

\vspace{0.1in}
\noindent \textit{\textbf{Case 1}: $\alpha^* \in Int(J)$.}
\vspace{0.1in}\\
Withouth loss of generality, assume $\alpha_n\in Int(J)$, for every $n>0$. Since $J$ is a phase separation interval,  $h_{\mu_n}(f) < I(\alpha_n)$, because each $\mu_n$ is ergodic and this implies
$$
h_{\mu_n}(f) + t_0 \alpha_n < I(\alpha_n) + t_0 \alpha_n. 
$$
Since  $I$ is concave, $g(\alpha):=I(\alpha)+t_0\alpha$ is also concave and therefore $g$ is continuous on $(\alpha_{\min}, \alpha_{\max})$. Thus, 
\begin{equation}\label{concaveeqn2}
P(t_0) = \limsup_{n \to \infty} \left( h_{\mu_n}(f) + t_0 \alpha_n \right) \leq \limsup_{n \to \infty} g(\alpha_n) = g(\alpha^*) \leq P(t_0)
\text{ and hence } g(\alpha^*) = P(t_0).
\end{equation}
On the other hand, by applying \eqref{affineeqstate} and \eqref{concaveeqn2}, we obtain 
\begin{equation}\label{affineeq10}
I(\alpha^*)+t_0\alpha^*=h_{\mu(f)}+ t_0\alpha^* \textrm{ and therefor } I(\alpha^*)=h_{\mu}(f).
\end{equation}
Consequently, $\mu$ cannot be ergodic by the hypotheses.

Let $\xi$ be the ergodic decomposition of $\mu$. By the entropy formula for ergodic decomposition, we have
$$
h_\mu(f) = \int h_\nu(f) \, d\xi(\nu), \quad \int \varphi \, d\mu = \int \left( \int \varphi \, d\nu \right) d\xi(\nu) = \alpha^*
$$
\begin{claim}
For $\xi$-almost every measure $\nu$, it holds $$ \int \varphi \, d\nu\not\in (b,c).$$ 
\end{claim}
\begin{proof}
By the definition of $I(\alpha)$, 
    $$
    I(\alpha^*)=\int h_\nu(f) \, d\xi(\nu) \leq \int I\left( \int \varphi \, d\nu \right)d\xi(\nu).
    $$
    On the other hand, by the concavity of $I(\alpha)$, we apply Jensen's inequality to obtain
    $$
    I(\alpha^*)\leq\int  I\left( \int \varphi \, d\nu \right) d\xi(\nu) \leq I\left( \int \left( \int \varphi \, d\nu \right) d\xi(\nu) \right) = I(\alpha^*) 
    $$
 and by \eqref{affineeq10}, we conclude
    
$$
\int h_\nu(f) \, d\xi(\nu) = \int I\left( \int \varphi \, d\nu \right) d\xi(\nu).
$$
But this implies
$$
\int \left[ I\left( \int \varphi \, d\nu \right) - h_\nu(f) \right] d\xi(\nu) = 0.
$$
By definition,  $I\left( \int \varphi \, d\nu \right) - h_\nu(f) \geq 0$ for all $\nu$. Consequently, we must have
$$
I\left( \int \varphi \, d\nu \right) - h_\nu(f) = 0 \quad \text{for } \xi\text{-almost every } \nu.
$$
That is, for $\xi$-almost every ergodic measure $\nu$:
\begin{equation}\label{affineeq11}
h_\nu(f) = I\left( \int \varphi \, d\nu \right) 
 \end{equation}

Now, by hypothesis, $$ \text{if } \int \varphi \, d\nu \in (b, c), \text{ then } h_\nu(f) < I\left( \int \varphi \, d\nu \right).$$ So, for $\xi$-almost every $\nu$ we obtain $$\int \varphi \, d\nu \notin (b, c)$$ and the claim is proved.
\end{proof}

Let us define the following sets:
$$
A = \left\{ \nu \text{ ergodic} : \int \varphi \, d\nu \leq b \right\}, \quad B = \left\{ \nu \text{ ergodic} : \int \varphi \, d\nu \geq c \right\}
$$
It is clear that $\xi(A \cup B) = 1$. Furthermore,  the function $g(\alpha) = I(\alpha) + t_0 \alpha$ is concave and \eqref{lemmaconcaveeq1} gives $g(b) = g(c) = P_0$.

\begin{claim}\label{claim:2}
For $\alpha \leq b$ or $\alpha \geq c$, we have $g(\alpha) \leq P_0$.
\end{claim}

\begin{proof}
First, suppose $\alpha \leq b$. In this case,  the concavity of $g$ implies, for any $\lambda \in [0,1]$, 
$$
g(\lambda \alpha + (1-\lambda) c) \geq \lambda g(\alpha) + (1-\lambda) g(c).
$$
Take $\lambda$ such that $b = \lambda \alpha + (1-\lambda) c$. 
Then
$$
g(b) \geq \frac{c - b}{c - \alpha} g(\alpha) + \frac{b - \alpha}{c - \alpha} g(c)
$$
By substituting $g(b) = P_0$ and $g(c) = P_0$, we get by a straightforward calculation:
$$ \quad P_0 c \geq (c - b) g(\alpha) + P_0 b $$
Which in turn implies
 $P_0 \geq g(\alpha)$. 

Now, assume $\alpha \geq c$ and consider $b < c \leq \alpha$. Analogously to the case $\alpha \leq b$, $\lambda \in [0,1]$ satisfying 
$$c = \lambda b + (1-\lambda) \alpha.$$
By concavity
$$
g(\lambda b + (1-\lambda) \alpha) \geq \lambda g(b) + (1-\lambda) g(\alpha).
$$
An analogous straightforward computation gives, after substituting  $g(b) = P_0$ and $g(c) = P_0$:
$$ \quad P_0 (c - b) \geq (c - b) g(\alpha),$$
and therefore $P_0 \geq g(\alpha)$. This concludes the proof of the claim.
\end{proof}

 From \eqref{affineeq11}, for $\xi$-almost every $\nu$ we have $h_\nu(f) = I(\alpha_\nu)$.
Therefore
$$
h_\nu(f) + t_0 \int \varphi \, d\nu = I(\alpha_\nu) + t_0 \alpha_\nu = g(\alpha_\nu) \leq P_0.
$$

Integrating with respect to $\xi$, we obtain
$$
\int \left( h_\nu(f) + t_0 \int \varphi \, d\nu \right) d\xi(\nu) \leq P_0,
$$
but the ergodic decomposition gives 
$$
\int \left( h_\nu(f) + t_0 \int \varphi \, d\nu \right) d\xi(\nu) = h_\mu(f) + t_0 \alpha^* = I(\alpha^*) + t_0 \alpha^* = g(\alpha^*) = P(t_0).
$$
Consequently, $P(t_0) \leq P_0$ and this contradiction finishes the proof of Case 1.

\vspace{0.1in}
\noindent\textit{\textbf{Case 2}: $\alpha^* \leq b$ or $\alpha^* \geq b$ .}
\vspace{0.1in}\\

In this case, Claim \ref{claim:2} gives $g(\alpha^{*})\leq P_0$. So, by \eqref{affineeqstate} and the definition of
$I$, we obtain
\[
  P(t_0)=h_{\mu}(f)+t_0\alpha^{*}\leq I(\alpha^{*})+t_0\alpha^{*}=g(\alpha^{*})\leq P_0,
\]
which contradicts $P(t_0)>P_0$.

Since in both cases we obtained a contradiction, we conclude that $I$ is affine on $[b,c]$, and the
proof is complete.

\end{proof}

\begin{remark}\label{rmk:afinity}
We would like to remark that Lemma \ref{lemma_affine_map} gives that $I|_{J}$ must have be of the form $$I(\alpha)= I(c) -t_0(\alpha-b).$$

\end{remark}

\begin{lemma}\label{S4:stretch}
Let $t\in\mathbb{R}$, let $\mu\in\mathcal{M}_f(X)$ and denote $\alpha=\int\varphi\,d\mu$. Then $\mu$ is
an equilibrium state of $t\varphi$ if and only if $\alpha\in\partial P(t)$ and $\mu$ is an
entropy maximizer at level $\alpha$. Moreover,
$$
  I_{\varphi}(\alpha)=P(t)-t\alpha\quad\text{for every }\alpha\in\partial P(t).
$$
\end{lemma}

\begin{proof}
Fix $\mu\in\mathcal{M}_f(X)$ and denote $\alpha=\int\varphi\,d\mu$. By the definition of
$I_{\varphi}$ and Lemma \ref{lemma_charach_interval}  we have
\begin{equation}\label{S4:chain}
  h_{\mu}(f)+t\int\varphi\,d\mu\leq I_{\varphi}(\alpha)+t\alpha\leq P(t).
\end{equation}
So, $\mu$ is an equilibrium state of $t_0\varphi$ if and only if both inequalities in
\eqref{S4:chain} are equalities.  On one hand, every level $\alpha$ admits an entropy maximizer and hence \eqref{S4:chain} gives
\begin{equation}\label{S7;eq}
    \SA:=\left\{\int \varphi d \mu; P(t)=h_\mu(f)+t\int \varphi d\mu \right\}=\left\{\alpha\in Dom(\varphi); I_{\varphi(\alpha)}=P(t)-t\alpha\right\}.
\end{equation}
On the other hand, by applying Theorem \ref{thm:subdiff} to $\mathcal{M}=\SM_f(X)$ gives 
\begin{equation}\label{S5;eq}
\partial P_{\mathcal{M}}(t)
=\overline{\operatorname{co}}\Big\{\int\varphi\,d\mu:\mu\in\mathcal{M}\Big\}.
\end{equation}

 Again, by upper semi-continuity and affinity the set $\SA$ is a closed interval which therefore coincides with its  closed convex hull. So, \eqref{S7;eq} and \eqref{S5;eq} give  
\begin{equation}\label{S6;eq}
   \partial P_{\mathcal{M}}(t)= \left\{\int \varphi d \mu; P(t)=h_\mu(f)+t\int \varphi d\mu \right\}=\left\{\alpha\in Dom(\varphi); I_{\varphi(\alpha)}=P(t)-t\alpha\right\}.
\end{equation}
which proves the desired  characterization of the
equilibrium states of $t\varphi$.
\end{proof}

\subsection{Proof of Theorem \ref{thm:separation}}
We are now in a position to provide the reader with a proof for Theorem \ref{thm:separation}. Let us begin by setting some notation that will be used throughout the proof. Let us consider the closed sets
$$  
\mathcal{M}^1 = \{\mu \in \SM_f(X) : \int\varphi\,d\mu \leq b\} \quad \text{and} \quad \mathcal{M}^2 = \{\mu \in \SM_f(X) : \int\varphi\,d\mu \geq c\}
$$  
and denote the pressure function restricted to these sets by $P^+(t)$ and $P^-(t)$, respectively. Observe that  $\mathcal{M}^1$ and $\mathcal{M}^2$ are convex. Indeed,  if $\mu_1, \mu_2 \in \mathcal{M}^1$ and $\lambda \in [0,1]$, then:
  $$
  \int\varphi\,d(\lambda\mu_1 + (1-\lambda)\mu_2) = \lambda\int\varphi\,d\mu_1 + (1-\lambda)\int\varphi\,d\mu_2 \leq \lambda b + (1-\lambda)b = b
  $$
Hence, 
$$
\lambda\mu_1 + (1-\lambda)\mu_2 \in \mathcal{M}^1 
$$
The same reasoning applies to $\mathcal{M}^2$. The convexity of $\mathcal{M}^1$ and $\mathcal{M}^2$ ensures that $\overline{\text{co}}(\mathcal{M}^1) = \mathcal{M}^1$ and $\overline{\text{co}}(\mathcal{M}^2) = \mathcal{M}^2$ and therefore 
$$
P_{\mathcal{M}^1}(t) = P_{\overline{\text{co}}(\mathcal{M}^1)}(t) \quad \text{and} \quad P_{\mathcal{M}^2}(t) = P_{\overline{\text{co}}(\mathcal{M}^2)}(t)
$$

\begin{proof}[Proof of Theorem \ref{thm:separation}]
Let $f: X\to X$ be a continuous map and $\varphi$ be a continuous observable. Assume the entropy function of $f$ is upper semi-continuous. 

\vspace{0.1in}
\noindent\textit{\textbf{$(1)\Rightarrow (2)$.}}
Suppose $J$ is a phase separation for the potential $\varphi$. In this case, Lemma \ref{lemma_affine_map} tell us that the map $I|_{J}$ has the form $I(\alpha)=I(b)-t_0(\alpha-b)$.
To begin with, let $P^+(t_0)$ and $P^-(t_0)$ be defined as above. We  begin with the following claim:
\begin{claim}\label{claimmaxP} For every $t \in \mathbb{R}$, it holds \begin{equation}\label{masPT}
    P(t_0) = \max\{P^+(t), P^-(t)\}.
\end{equation}
\end{claim}
\begin{proof}
To begin with, notice that $\max\{P^+(t), P^-(t)\} \leq P(t)$. By  Lemma \ref{lemma_charach_interval}  $$P(t) = \sup \{ I(\alpha) + t\alpha; \alpha \in [\alpha_{\min}, \alpha_{\max}] \}.$$ 
 First notice that if $\alpha \in [\alpha_{\min}, b]$, then for any $\mu$ satisfying $\int \varphi \, d\mu = \alpha$,  we have $\mu \in \mathcal{M}^1$. Thus
        $$
        h_\mu(f) + t\alpha \leq P^+(t)
        $$
By taking the supremum over all such measures, we conclude 
        $$
        \sup_{\alpha \in [\alpha_{\min}, b]} \{ I(\alpha) + t\alpha \} \leq P^+(t).
        $$
An analogous reasoning gives $$\sup \{ I(\alpha) + t\alpha; c\leq \alpha \leq  \alpha_{\max}\} \leq P^-(t),$$
whenever $\alpha\in [b,\alpha_{max}]$. Finally, if $\alpha \in [b,c]$, the formula $I(\alpha)=I(b)-t_0(\alpha-b)$ implies that the maximum of $I|_{J}$ is achieved in $\{b,c\}$. This immediately gives the reverse inequality:  
  $$P(t_0)\leq\max\{P^+(t), P^-(t)\}$$
  Finishing the proof of the claim.
\end{proof}

The next step is to show that, for $t_0$ given as in Lemma \ref{lemma_affine_map}, if holds 
$$P^{+}(t_0)=P^{-}(t_0)=P(t_0).$$
To see this, define $g(\alpha)=I(\alpha)+t_0\alpha$ and recall by Lemma \ref{lemma_affine_map} $I|_{J}$ is affine with slope $-t_0$, that is  $I(\alpha)=I(b)-t_0(\alpha-b)$. Consequently, $$g(\alpha)=I(b)+t_0b=I(c)+t_0c:=P_0, \text{ for every } \alpha\in[b,c].$$ We claim that
$g\leq P_0$ on $[\alpha_{\min},\alpha_{\max}]$. Otherwise,
there is $\alpha$ such that  $g(\alpha)>P_0$. Assume $\alpha<b$ and fix $0<\lambda<1$
such that $$b=\lambda\alpha+(1-\lambda)c.$$ 
By the concavity of $g$, we have
$$
g(b)\geq\lambda g(\alpha)+(1-\lambda)g(c)>P_0,
$$
which is a contradiction. The case $\alpha>c$ is analogous.
Hence, Lemma \ref{lemma_charach_interval} gives $$P(t_0)=\sup \{g(\alpha)+t_0\alpha; \alpha\in [\alpha_{\min},\alpha_{max}]\}=P_0.$$
Consequently, Claim \ref{claimmaxP} gives  $$P^{\pm}(t_0)\leq P(t_0)=P_0,$$ and our assertion is proved.

To finish the proof, we will prove that $P(t)$ is not differentiable at $t_0$.  Fix $\alpha\in[b,c]$. Since $I(\alpha)+t_0\alpha=P_0=P(t_0)$, Lemma \ref{thm:subdiff}
gives
$$
P(t)\geq I(\alpha)+t\alpha
=I(\alpha)+t_0\alpha+\alpha(t-t_0)
=P(t_0)+\alpha(t-t_0).
$$
Therefore, $\alpha\in\partial P(t_0)$. Consequently, $[b,c]\subset \partial P(t_0)$ and hence $P$ is not differentiable.

\vspace{0.1in}
\noindent\textit{\textbf{$(2)\Rightarrow (1)$.}} Let $t_0$ be as in item (2) and let $\nu$ be an ergodic measure
with $\alpha=\int\varphi\,d\nu\in(b,c)$. Suppose, by contradiction, that $h_{\nu}(f)=I(\alpha)$. Since
$\alpha\in J\subset\partial P(t_0)$, Lemma \ref{S4:stretch} implies that $\nu$ is an equilibrium state of
$t_0\varphi$. Hence, $\nu$ is a pure phase of $t_0\varphi$ whose average of $\varphi$ belongs to $(b,c)$,
which contradicts item (2). So, $h_{\nu}(f)<I(\alpha)$, and $J$ is a phase-separation interval for
$\varphi$.

To conclude the proof, assume that (1) and (2) hold and let $t_0$ be as in item (2).  As in the proof of Corollary \ref{cor:horseshoe}, the minimum and the maximum of $\partial P(t_0)$ are the averages
of $\varphi$ with respect to two ergodic equilibrium states $\mu^{-}$ and $\mu^{+}$ of $t_0\varphi$. Since
$[b,c]\subset\partial P(t_0)$, we obtain
\[
  \int\varphi\,d\mu^{-}\leq b<c\leq\int\varphi\,d\mu^{+}.
\]

Finally, let $\mu$ be an equilibrium state of $t_0\varphi$ whose average of $\varphi$ lies in $(b,c)$, and let
$\xi$ be its ergodic decomposition. By item (2), $\mu$ is not ergodic. Besides, we have
\[
  \int\left(P(t_0)-h_{\nu}(f)-t_0\int\varphi\,d\nu\right)d\xi(\nu)
  =P(t_0)-h_{\mu}(f)-t_0\int\varphi\,d\mu=0.
\]
By the variational principle, the integrand on the left-hand side is non-negative, and hence it vanishes for
$\xi$-almost every $\nu$. In other words, $\xi$-almost every $\nu$ is a pure phase of $t_0\varphi$, and $\mu$ is
a non-trivial mixture of pure phases. The proof is complete.

\end{proof}

\section{Constructing potentials with phase separation}\label{S5}

Our goal in this section is to prove Theorem \ref{thm:main}. Hereafter, we assume that $f\colon X\to X$ is a Lipschitz entropy-expansive map admitting $n+1$ pairwise
disjoint sharply isolated sets $\Lambda_1,\dots,\Lambda_{n+1}\subset X$ with
\[
  h_1>h_2>\cdots>h_{n+1}>0,\qquad\text{where }h_i:=h_{\mathrm{top}}(f|_{\Lambda_i}).
\]
Let $L>1$ be the Lipschitz constant of $f$, enlarged if necessary, and let $e$ be the
entropy-expansive constant of $f$. For $N\geq1$ and $\varepsilon>0$, let us define the sets
\[
  B_N(x,\varepsilon):=\{y:d_N(x,y)<\varepsilon\},\qquad
  d_N(x,y):=\max_{0\leq j<N}d(f^jx,f^jy)
\]
and
\[
  \Lambda_i(N,\varepsilon):=\{x\in X:d(f^jx,\Lambda_i)<\varepsilon,\ 0\leq j<N\}.
\]

Let us fix the scales that will be used throughout the section. The order in which they are
chosen is important. To begin with, we choose $\varepsilon_1>0$ satisfying
$6\varepsilon_1<e$ and so small that the estimate in Definition \ref{def:sharp} is available for
every $\Lambda_i$. This is possible, because there are finitely many sets $\Lambda_i$. Thus,
for each $i=1,\dots,n+1$ there are $\varepsilon_{0,i}>0$, $C_i\geq1$ and $D_i\geq0$ such that
\[
  S\bigl(N,\varepsilon_1,\Lambda_i(N,\varepsilon_{0,i})\bigr)\leq C_iN^{D_i}e^{h_iN}
  \quad\text{for every }N\geq1.
\]
Once $\varepsilon_1$ is fixed, we choose $\varepsilon_0$. Since the sets $\Lambda_i$ are
isolated and pairwise disjoint, one can find
\begin{equation}\label{S5:epszero}
  0<\varepsilon_0<\min_{i\neq j}\frac{d(\Lambda_i,\Lambda_j)}{L+2}
\end{equation}
such that $\varepsilon_0\leq\varepsilon_{0,i}$ and $\varepsilon_0<r_i$ for every $i=1,\dots,n+1$,
where $r_i>0$ is given by the isolation of $\Lambda_i$. Indeed, each one of these conditions holds for every sufficiently
small $\varepsilon_0$. Besides, we have
$\Lambda_i(N,\varepsilon_0)\subset\Lambda_i(N,\varepsilon_{0,i})$. So, by setting
$C:=\max_iC_i$ and $D:=\max_iD_i$, we obtain

\begin{equation}\label{S5:counting}
  S\bigl(N,\varepsilon_1,\Lambda_i(N,\varepsilon_0)\bigr)\leq CN^{D}e^{h_iN}
  \quad\text{for every }N\geq1\text{ and every }i=1,\dots,n+1.
\end{equation}
Finally, set $R:=h_{\mathrm{top}}(f)+1$. By the definition of topological entropy, we can fix
$C'\geq1$ such that
\begin{equation}\label{S5:countingX}
  S(N,\varepsilon_1,X)\leq C'N^{D}e^{RN}\quad\text{for every }N\geq1.
\end{equation}
We stress that $\varepsilon_0$ depends on $\varepsilon_1$, and that no inequality between
them is needed in what follows.

\subsection{Constructing the potential}

Let us fix some constants. Choose  $0<\beta_1<\beta_2<\cdots<\beta_n$,  $\beta_0\in(0,\beta_1)$, and set
\begin{equation}\label{eq:ci}
c_1:=0,\qquad
c_{i+1}:=c_i+\frac{h_i-h_{i+1}}{\beta_i}\quad (i=1,\dots,n).
\end{equation}
By construction, one has
\begin{equation}\label{eq:crossing}
h_i+\beta_ic_i=h_{i+1}+\beta_ic_{i+1}\qquad (i=1,\dots,n).
\end{equation}
Since $h_i>h_{i+1}$ and $\beta_i>0$, the levels satisfy
$0=c_1<c_2<\cdots<c_{n+1}$.

Fix $A>0$ and put, for $\rho>0$,
\begin{equation}\label{eq:delta}
\delta_\rho:=A\,\frac{1+\log(1+\rho)}{\rho},\qquad
\kappa(m):=\sum_{j=1}^{m}\delta_j\quad(m\in\mathbb N).
\end{equation}
The previous functions $\delta_\rho$ and $\kappa(m)$ will be crucial for
constructing the potential $\varphi$, and to clarify our arguments, the following
two claims detail their qualitative behavior.

\begin{claim}\label{cl:delta}
The function $\rho\mapsto\delta_\rho$ is strictly decreasing on $(0,\infty)$ and
satisfies $$\lim_{\rho\to0}\delta_\rho=\infty \text{ and }
\lim_{\rho\to\infty}\delta_\rho=0.$$
\end{claim}
\begin{proof}
The proof is a straightforward calculus exercise and will be omitted.
\end{proof}

\begin{claim}\label{cl:kappa}
There is $C_1=C_1(A)>0$ such that $\kappa(m)\ge\frac{A}{2}\log^2m-C_1$ for all
$m\ge1$, and consequently
\begin{equation}\label{eq:Sstar}
S_*:=\sum_{m\ge1}C\,m^{D}e^{-\beta_0\kappa(m)}<\infty.
\end{equation}
\end{claim}
\begin{proof}
To begin with, observe that $\delta_j\ge A\frac{\log j}{j}$. Now, it is easy to
see that $s\mapsto\frac{\log s}{s}$ is decreasing on $[3,\infty)$ and hence
$$
\kappa(m)\ \ge\ A\int_3^{m}\frac{\log s}{s}\,ds=\frac{A}{2}\big(\log^2m-\log^23\big).
$$
To conclude the proof, notice that
$Cm^{D}e^{-\beta_0\kappa(m)}\le Ce^{\beta_0C_1}m^{D-\frac{A\beta_0}{2}\log m}$
and the exponent tends to $-\infty$. This gives $S_*<\infty$ and the proof is
complete.
\end{proof}

\begin{claim}\label{cl:envelope}
Put $\beta_{n+1}:=+\infty$ and
$$
H(\beta):=\max_{1\le i\le n+1}\{h_i+\beta c_i\}.
$$
Then $H(\beta)=h_j+\beta c_j$ for every $\beta\in[\beta_{j-1},\beta_j]$ and every
$j=1,\dots,n+1$. 
\end{claim}

\begin{proof}
First, let us write $\ell_i(\beta)=h_i+\beta c_i$. By \eqref{eq:crossing}, $\ell_{i+1}(\be_i)=\ell_i(\be_i)$ and therefore
\begin{equation}\label{eq:twolines}
\ell_{i+1}(\beta)\le\ell_i(\beta)\ \text{ for }\beta\le\beta_i,
\qquad
\ell_i(\beta)\le\ell_{i+1}(\beta)\ \text{ for }\beta\ge\beta_i ,
\end{equation}
because  $c_i<c_{i+1}$. Fix $j$ and $\beta\in[\beta_{j-1},\beta_j]$. If $i>j$, then
$$\beta\le\beta_j\le\beta_{j+1}\le\cdots\le\beta_{i-1},$$ 
so applying the first
inequality of \eqref{eq:twolines} successively at $\beta_{i-1},\dots,\beta_j$
gives $$\ell_i(\beta)\le\ell_{i-1}(\beta)\le\cdots\le\ell_j(\beta).$$ 
Proceeding analogously, we obtain 
$$\ell_i(\beta)\le\ell_{i+1}(\beta)\le\cdots\le\ell_j(\beta),$$
for the case $j>i$. In both cases $\ell_i(\beta)\le\ell_j(\beta)$, which proves the claim.
\end{proof}
Notice that, as an immediate consequence of the previous,  one has  $$H(\beta_i)=h_i+\beta_ic_i=h_{i+1}+\beta_ic_{i+1},$$
for every $i=1,\dots,n$, and $H(\beta)\ge h_1>0$ for every $\beta\ge0$, because $$\ell_1(\beta)=h_1+\beta\cdot0=h_1.$$
Next, we construct the potential $\varphi$. Let us begin by choosing the following
constants:
\begin{align}
&\lambda>0\ \text{ with }\ 2(n+1)\,S_*\sum_{g\ge1}C'g^{D}e^{-\lambda g}<1;
\label{eq:lambda}\\
&\Gamma_1:=\max\Big\{\delta_1,\ \frac{R+2\lambda}{\beta_0}\Big\},\qquad
\Gamma_i:=\Gamma_1+c_i\quad(i=1,\dots,n+1),
\label{eq:Gamma}
\end{align}
so that
\begin{equation}\label{eq:levels}
c_i-\Gamma_i=c_1-\Gamma_1=-\Gamma_1\ \text{ for every }i,
\qquad \Gamma_{n+1}>\cdots>\Gamma_1\ge\delta_1 .
\end{equation}
Define the function
\begin{equation}\label{eq:rho}
\rho(u):=\log_L(\varepsilon_0/u)\qquad\text{for }u>0 .
\end{equation}
For $i=1,\dots,n+1$, define
\begin{equation}\label{eq:Delta}
\Delta_i(u):=
\begin{cases}
0, & u=0,\\
\min\{\Gamma_i,\ \delta_{\rho(u)}\}, & 0<u<\varepsilon_0,\\
\Gamma_i, & u\ge\varepsilon_0 .
\end{cases}
\end{equation}
Writing $u_i(x):=d(x,\Lambda_i)$, define the potential $\varphi$ by
\begin{equation}\label{eq:phi}
\varphi(x):=\max_{1\le i\le n+1}\big\{c_i-\Delta_i(u_i(x))\big\}.
\end{equation}

At this point, let us explain the main qualitative properties of $\varphi$. First
define $\ell:X\to\{0,1,\dots,n+1\}$ by
$$
\ell(x)=
\begin{cases}
i, & \text{if } u_i(x)<\varepsilon_0,\\
0, & \text{otherwise.}
\end{cases}
$$
Observe that $\ell$ labels the points in $X$ according to their proximity to the
sets $\Lambda_i$. In addition, since each $u_i$ is continuous, the set
$\mathcal N:=\ell^{-1}(0)$ is closed. The following proposition asserts that a
point which starts close to some $\Lambda_i$ cannot immediately jump to stay
close to a different piece $\Lambda_j$.

\begin{proposition}\label{prop:label}
The function $\ell$ is well defined, and there is no $x$ satisfying
$\ell(x)=i$ and $\ell(f(x))=j$ with $i\neq j$ and $i,j\neq0$.
\end{proposition}
\begin{proof}
To show that $\ell$ is well defined, assume that there is $x$ so that
$\ell(x)=i$ and $\ell(x)=j$ with $i\neq j$. This implies
$u_i(x),u_j(x)<\varepsilon_0$ and therefore
$$
d(\Lambda_i,\Lambda_j)\le d(\Lambda_i,x)+d(x,\Lambda_j)<2\varepsilon_0 .
$$
But this contradicts the choice of $\varepsilon_0$. Consequently, we
cannot have two distinct nonzero labels at the same point. Furthermore, the
definition of $\ell$ forbids $\ell(x)=0$ and $\ell(x)\neq0$ simultaneously.
Therefore, $\ell$ is well defined.

Now, suppose $\ell(x)=i$ and $\ell(f(x))=j$ with $i\neq j$ and
$i,j\neq0$. Take any $p\in\Lambda_i$ realising the distance
$d(\Lambda_i,x)=u_i(x)$. By the invariance of $\Lambda_i$ and the Lipschitz
property of $f$ we obtain
$$
u_i(f(x))\le d(f(x),f(p))\le L\,u_i(x)<L\varepsilon_0 .
$$
On the other hand, $\ell(f(x))=j$ gives $u_j(fx)<\varepsilon_0$, whence
$$
d(\Lambda_i,\Lambda_j)<(L+1)\varepsilon_0<(L+2)\varepsilon_0,
$$
contradicting \eqref{S5:epszero}. This concludes the proof.
\end{proof}

\begin{lemma}\label{lem:neutral}
If $\mu\in\mathcal{M}_f(X)$ and $\mu(\mathcal{N})=0$, then
$\mu(\Lambda_1\cup\cdots\cup\Lambda_{n+1})=1$.
\end{lemma}
\begin{proof}
We begin by denoting $$Y_i=\{x:\ell(f^k(x))=i\ \ \forall k\geq0\}.$$ 
Notice that 
$\mu(f^{-k}(\mathcal{N}))=0$ for every $k\geq0$, and hence Proposition \ref{prop:label}
gives $$\mu(Y_1\cup\cdots \cup Y_{n+1})=1.$$ Now, suppose $\mu(Y_i)>0$ and let $\nu$ be
the normalized restriction of $\mu$ to $Y_i$. Since
$f(Y_i)\subset Y_i$ and the measure $\nu$ is invariant,  we obtain 
$$ f(K)=K, \text{ where } K=\operatorname{supp}\nu.$$  So, every point of
$K$ belongs to a full orbit contained in $K$. Moreover,
$K\subset\overline{Y_i}\subset \overline{B_{\eps_0}(\Lambda_i)}$ and $\varepsilon_0<r_i$. Thus $K\subset\Lambda_i$,
that is, $\mu(Y_i\setminus\Lambda_i)=0$. Summing over $i$, the
result follows.
\end{proof}

We can now prove the continuity of $\varphi$.

\begin{lemma}\label{lem:phi}
The potential $\varphi$ satisfies the following properties:
\begin{enumerate}
\item $\varphi$ is continuous and bounded;
\item $\varphi|_{\Lambda_i}\equiv c_i$ for $i=1,\dots,n+1$;
\item $\varphi(x)=c_i-\Delta_i(u_i(x))$ whenever $\ell(x)=i$, and
$\varphi\equiv-\Gamma_1$ on $\mathcal N$.
\end{enumerate}
\end{lemma}
\begin{proof}
It is clear that $\varphi$ is bounded, by construction. To see that $\Delta_i$ is
continuous, first observe that it is a minimum of continuous functions on
$(0,\varepsilon_0)$. In addition, if $u\to\varepsilon_0$ then $\rho(u)\to0$ and
hence $\delta_{\rho(u)}\to+\infty$ and $\Delta_i\equiv\Gamma_i$ near
$\varepsilon_0$. On the other hand, $\rho(u)\to\infty$ when $u\to0$, therefore
$\delta_{\rho(u)}\to0$. As $\varphi$ is the maximum of finitely many
continuous functions, this proves that $\varphi$ is continuous and completes the
proof of item (1).

Now, let us prove item (2). If $x\in\Lambda_i$ then $u_i(x)=0$ and
$u_j(x)\ge d(\Lambda_i,\Lambda_j)>\varepsilon_0$ for every
$j\neq i$, so that $\Delta_j(u_j(x))=\Gamma_j$. So, \eqref{eq:levels} gives
$$
\varphi(x)=\max\Big\{c_i,\ \max_{j\neq i}\{c_j-\Gamma_j\}\Big\}
=\max\{c_i,\,-\Gamma_1\}=c_i,
$$
because $c_i\ge0>-\Gamma_1$.

To prove (3), assume $\ell(x)=i$. In this case
$$u_j(x)\ge d(\Lambda_i,\Lambda_j)-u_i(x)>\varepsilon_0,$$ for every
$j\neq i$. Thus $\Delta_j(u_j(x))=\Gamma_j$ for every $j\neq i$
and, using \eqref{eq:levels} and $\Delta_i(u_i(x))\le\Gamma_i$, we obtain
\begin{align*}
    \varphi(x)=\max\big\{c_i-\Delta_i(u_i(x)),\ -\Gamma_1\big\}
  &=  \max\big\{c_i-\Delta_i(u_i(x)),\ c_i-\Gamma_i\big\}\\&=c_i-\Delta_i(u_i(x)).
\end{align*}

Finally, if $x\in\mathcal N$ then $u_j(x)\ge\varepsilon_0$, and
hence $\Delta_j(u_j(x))=\Gamma_j$, for every $j$; by \eqref{eq:levels} every entry
of the maximum \eqref{eq:phi} equals $-\Gamma_1$.
\end{proof}

\begin{remark}\label{rmk:holder}
We would like to remark that the potential $\varphi$ is continuous but, by
construction, has only a logarithmic modulus of continuity. Consequently, $\varphi$
is not H\"older continuous.
\end{remark}

\subsection{Proof of Theorem~\ref{thm:main}}\label{S5:sub-proof}
After defining the potential $\varphi$, we are in a position of proving Theorem \ref{thm:main}. For
$\beta\geq\beta_0$ recall from Claim \ref{cl:envelope} that

\begin{equation}\label{S5:H}
  H(\beta):=\max_{1\leq i\leq n+1}\{h_i+\beta c_i\}\geq h_1>0.
\end{equation}
The last ingredient needed for the proof is the following.

\setcounter{theorem}{5}
\begin{lemma}\label{S5:key}
For every $\beta\geq\beta_0$ and every $\mu\in\mathcal{M}_f(X)$,
\[
  h_{\mu}(f)+\beta\int\varphi\,d\mu\leq H(\beta)-\lambda\,\mu(\mathcal{N}).
\]
\end{lemma}

The proof of this lemma uses the sharp isolation of the sets $\Lambda_i$. Due to its
technical character, we postpone its proof until subsection~\ref{S5:sub-key}. Before proving
Theorem~\ref{thm:main}, we need to know which pieces realize the maximum in \eqref{S5:H}. For this
sake, let us denote
\[
  \mathcal{I}(\beta):=\{1\leq i\leq n+1:h_i+\beta c_i=H(\beta)\}.
\]

\begin{claim}\label{S5:indices}
Put $\beta_{n+1}:=+\infty$. Then it holds:
\begin{enumerate}
  \item[(a)] $\mathcal{I}(\beta_j)=\{j,j+1\}$, for every $j=1,\dots,n$;
  \item[(b)] $\mathcal{I}(\beta)=\{j\}$, for every $j=1,\dots,n+1$ and every
  $\beta\in[\beta_{j-1},\beta_j)$ with $\beta\notin\{\beta_1,\dots,\beta_n\}$.
\end{enumerate}
\end{claim}

\begin{proof}
By \eqref{eq:ci}, for every $i=1,\dots,n$ one has
\begin{equation}\label{S5:difference}
  (h_{i+1}+\beta c_{i+1})-(h_i+\beta c_i)=(c_{i+1}-c_i)(\beta-\beta_i).
\end{equation}
Since $c_i<c_{i+1}$, the right-hand side is positive if $\beta>\beta_i$, vanishes if
$\beta=\beta_i$ and is negative if $\beta<\beta_i$.

If $\beta=\beta_j$, then \eqref{S5:difference} says that the numbers $h_i+\beta c_i$ strictly
increase for $1\leq i\leq j$, coincide for $i\in\{j,j+1\}$ and strictly decrease for
$j+1\leq i\leq n+1$. This proves item (a). If $\beta$ is as in item (b), then
$\beta>\beta_i$ for every $i<j$ and $\beta<\beta_i$ for every $j\leq i\leq n$. Hence, the
numbers $h_i+\beta c_i$ strictly increase for $1\leq i\leq j$ and strictly decrease for
$j\leq i\leq n+1$. This proves item (b).
\end{proof}

Now we prove Theorem~\ref{thm:main}.

\begin{proof}[Proof of Theorem~\ref{thm:main}]
Let $c_1,\dots,c_{n+1}$ and $\varphi$ be given by \eqref{eq:ci} and \eqref{eq:phi},
respectively. By construction, one has $0=c_1<c_2<\cdots<c_{n+1}$. The continuity of
$\varphi$ and the equalities $\varphi|_{\Lambda_i}\equiv c_i$ were established in
Lemma \ref{lem:phi}. Moreover, \eqref{eq:phi} gives $\varphi\leq c_{n+1}$, with equality
on $\Lambda_{n+1}$, and hence $c_{n+1}=\max\varphi$.

Next, let us fix measures of maximal entropy for the pieces. Since $f$ is entropy-expansive,
the entropy map is upper semicontinuous. For each $i=1,\dots,n+1$, the set of measures
$\mu\in\mathcal{M}_f(X)$ satisfying $\mu(\Lambda_i)=1$ is compact, because $\Lambda_i$ is
closed. Hence, the entropy map attains its maximum on this set, and this maximum is $h_i$ by
the variational principle. So, $f|_{\Lambda_i}$ has measures of maximal entropy.
Besides, let $\mu$ be a measure of maximal entropy of
$f|_{\Lambda_i}$ and let $\xi$ be its ergodic decomposition. Then
$\xi$-almost every $\nu$ satisfies $\nu(\Lambda_i)=1$, and hence
$h_{\nu}(f)\leq h_i$. Since $\int h_{\nu}(f)\,d\xi(\nu)=h_{\mu}(f)=h_i$,
we obtain $h_{\nu}(f)=h_i$ for $\xi$-almost every $\nu$. Therefore,
we can take an ergodic measure of maximal entropy of
$f|_{\Lambda_i}$, which we denote by $\mu_i$. which we denote by
$\mu_i$. Since $\varphi|_{\Lambda_i}\equiv c_i$, we
have
\begin{equation}\label{S5:mui}
  h_{\mu_i}(f)=h_i\quad\text{and}\quad\int\varphi\,d\mu_i=c_i\qquad(i=1,\dots,n+1).
\end{equation}

\vspace{0.1in}
\textbf{\textit{Item (1):}} Fix $\beta\geq\beta_0$. On one hand, Lemma~\ref{S5:key} gives
\[
  h_{\mu}(f)+\beta\int\varphi\,d\mu\leq H(\beta)\quad\text{for every }\mu\in\mathcal{M}_f(X),
\]
and hence $P(\beta)\leq H(\beta)$. On the other hand, by \eqref{S5:mui} we have
\[
  P(\beta)\geq h_{\mu_i}(f)+\beta\int\varphi\,d\mu_i=h_i+\beta c_i
  \quad\text{for every }i=1,\dots,n+1.
\]
Therefore,
\begin{equation}\label{S5:pressure}
  P(\beta)=H(\beta)=\max_{1\leq i\leq n+1}\{h_i+\beta c_i\}
  \quad\text{for every }\beta\geq\beta_0.
\end{equation}
By Claim~\ref{cl:envelope}, it holds $P(\beta)=h_i+\beta c_i$ for every
$\beta\in[\beta_{i-1},\beta_i]$ and every $i=1,\dots,n+1$. So, $P$ is affine on each
of the intervals $[\beta_0,\beta_1],[\beta_1,\beta_2],\dots,[\beta_n,\infty)$ and, in
particular, it is analytic at every point of
$(\beta_0,\infty)\setminus\{\beta_1,\dots,\beta_n\}$. Besides, for $1\leq i\leq n$, the
left and the right derivatives of $P$ at $\beta_i$ are $c_i$ and $c_{i+1}$,
respectively. Since $c_i<c_{i+1}$, $P$ is not differentiable at $\beta_i$, i.e.,
$\varphi$ has a first-order phase transition at $\beta_i$. This proves item (1).

\vspace{0.1in}
\textbf{\textit{Item (2):}} Fix $\beta\geq\beta_0$. We are going to show that the equilibrium
states of $\beta\varphi$ are exactly the convex combinations of measures of maximal entropy
of the maps $f|_{\Lambda_i}$ with $i\in\mathcal{I}(\beta)$. By Claim~\ref{S5:indices}, this
proves item (2), because the convex combinations of measures of maximal entropy of a single
$f|_{\Lambda_i}$ are measures of maximal entropy of $f|_{\Lambda_i}$.

First, let $i\in\mathcal{I}(\beta)$ and let $\nu$ be a measure of maximal entropy of
$f|_{\Lambda_i}$. By \eqref{S5:pressure}, we have
\[
  h_{\nu}(f)+\beta\int\varphi\,d\nu=h_i+\beta c_i=H(\beta)=P(\beta),
\]
and hence $\nu$ is an equilibrium state of $\beta\varphi$. Since the entropy map is affine,
the same holds for the convex combinations of such measures.

Conversely, let $\mu$ be an equilibrium state of $\beta\varphi$. By \eqref{S5:pressure} and
Lemma~\ref{S5:key}, one has
\[
  H(\beta)=P(\beta)=h_{\mu}(f)+\beta\int\varphi\,d\mu
  \leq H(\beta)-\lambda\,\mu(\mathcal{N}).
\]
Since $\lambda>0$, this forces $\mu(\mathcal{N})=0$. By Lemma \ref{lem:neutral}, we obtain
\[
  \mu(\Lambda_1\cup\cdots\cup\Lambda_{n+1})=1.
\]
Set $p_i:=\mu(\Lambda_i)$ and, whenever $p_i>0$, let $\nu_i$ be the measure given by
$\nu_i(E)=\mu(E\cap\Lambda_i)/p_i$. Since the sets $\Lambda_i$ are pairwise disjoint and
invariant, one has $\nu_i\in\mathcal{M}_f(X)$, $\nu_i(\Lambda_i)=1$ and
$\mu=\sum_{p_i>0}p_i\nu_i$. In particular, $\int\varphi\,d\nu_i=c_i$ and, by the variational
principle, $h_{\nu_i}(f)\leq h_i$. Since the entropy map is affine, we obtain
\[
  H(\beta)=h_{\mu}(f)+\beta\int\varphi\,d\mu
  =\sum_{p_i>0}p_i\bigl(h_{\nu_i}(f)+\beta c_i\bigr)
  \leq\sum_{p_i>0}p_i(h_i+\beta c_i)\leq H(\beta).
\]
So, all the previous inequalities are equalities. This implies $h_{\nu_i}(f)=h_i$ and
$h_i+\beta c_i=H(\beta)$ whenever $p_i>0$. In other words, $\nu_i$ is a measure of maximal
entropy of $f|_{\Lambda_i}$ and $i\in\mathcal{I}(\beta)$, whenever $p_i>0$. This proves
item (2). Notice that $\mathcal{I}(\beta)=\{n+1\}$ for every $\beta>\beta_n$, so that the
equilibrium states of $\beta\varphi$ do not depend on $\beta>\beta_n$.

\vspace{0.1in}
\textbf{\textit{Item (3):}} Fix $1\leq i\leq n$. By item (2), the averages of $\varphi$ with
respect to the equilibrium states of $\beta_i\varphi$ are the numbers
$sc_i+(1-s)c_{i+1}$, with $s\in[0,1]$. So, Lemma~\ref{S4:stretch} gives
\begin{equation}\label{S5:subdiff}
  \partial P(\beta_i)=[c_i,c_{i+1}].
\end{equation}
Now, let $\nu$ be a pure phase of $\beta_i\varphi$. By item (2), we have
$\nu(\Lambda_i\cup\Lambda_{i+1})=1$. Since $\nu$ is ergodic and the sets $\Lambda_i$ and
$\Lambda_{i+1}$ are disjoint and invariant, either $\nu(\Lambda_i)=1$ or
$\nu(\Lambda_{i+1})=1$. In the first case $\int\varphi\,d\nu=c_i$, and in the second one
$\int\varphi\,d\nu=c_{i+1}$. Hence, no pure phase of $\beta_i\varphi$ has its average of
$\varphi$ in $(c_i,c_{i+1})$. This means that $J=[c_i,c_{i+1}]$ and $t_0=\beta_i$ satisfy item
(2) of Theorem~\ref{thm:separation}. Therefore, $[c_i,c_{i+1}]$ is a phase-separation interval for
$\varphi$, on which $I_{\varphi}$ is affine with slope $-\beta_i$.

To conclude the proof, assume that $\mathcal{M}^{e}_f(X)$ is connected. By
\cite{LOS}, this is the case if $\mathcal{M}^{e}_f(X)$ is dense in $\mathcal{M}_f(X)$. Since
the map $\mu\mapsto\int\varphi\,d\mu$ is continuous, the set
\[
  \left\{\int\varphi\,d\mu:\mu\in\mathcal{M}^{e}_f(X)\right\}
\]
is an interval. By \eqref{S5:mui}, and since $\mu_i$ and $\mu_{i+1}$ are ergodic, this
interval contains $c_i$ and $c_{i+1}$. Consequently, every $\alpha\in[c_i,c_{i+1}]$ is the
average of $\varphi$ with respect to some ergodic measure, i.e., $[c_i,c_{i+1}]$ is of
deficit type. This proves item (3) and completes the proof of Theorem \ref{thm:main}.
\end{proof}

Observe that if each $f|_{\Lambda_i}$ has a unique measure of maximal entropy $\mu_i$, then
item (2) says that the equilibrium states of $\beta_i\varphi$ are the measures
$s\mu_i+(1-s)\mu_{i+1}$, with $s\in[0,1]$. Hence, exactly two pure phases coexist at each
$\beta_i$, namely $\mu_i$ and $\mu_{i+1}$, and $\beta\varphi$ has a unique equilibrium state
for every other $\beta\geq\beta_0$.

\begin{remark}\label{S5:deficit}
Lemma~\ref{S5:key} also gives an estimate for the entropy deficit. Indeed, by
\eqref{S5:subdiff} and Lemma~\ref{S4:stretch}, one has
$I_{\varphi}(\alpha)=H(\beta_i)-\beta_i\alpha$ for every $\alpha\in[c_i,c_{i+1}]$. So, by
applying Lemma~\ref{S5:key} with $\beta=\beta_i$, we obtain
\[
  h_{\mu}(f)\leq I_{\varphi}\left(\int\varphi\,d\mu\right)-\lambda\,\mu(\mathcal{N})
  \quad\text{for every }\mu\in\mathcal{M}_f(X)\text{ with }
  \int\varphi\,d\mu\in[c_i,c_{i+1}].
\]
If, in addition, $\mu$ is ergodic and its average of $\varphi$ lies in $(c_i,c_{i+1})$, then
$\mu(\mathcal{N})>0$. Otherwise, Lemma \ref{lem:neutral} and the ergodicity of $\mu$ would give $\mu(\Lambda_j)=1$ for some
$j$, and hence $\int\varphi\,d\mu=c_j\notin(c_i,c_{i+1})$. In other words, the
entropy deficit of an ergodic measure at an intermediate level is at least proportional to
the time spent by its typical orbits away from the pieces.
\end{remark}

\subsection{Proof of Lemma~\ref{S5:key}}\label{S5:sub-key}
In this subsection we prove Lemma~\ref{S5:key}. The proof benefits from the sharp isolation of
the sets $\Lambda_i$, in the form of the estimate \eqref{S5:counting}, and is based on a
series of lemmas. The first one is as follows.

\begin{lemma}\label{lem:tent}
Let $x\in X$, and suppose $\ell(f^kx)=i$ for $s\le k<s+m$ and
$\ell(f^{s+m}x)=0$. Then
\[
\sum_{k=s}^{s+m-1}\Delta_i\big(u_i(f^kx)\big)\ \ge\ \kappa(m)\ \ge\
\frac{A}{2}\log^2m-C_1 .
\]
\end{lemma}
\begin{proof}
Recall from the proof of Proposition \ref{prop:label} that one has
$u_i(f^{k+1}(x))\le L\,u_i(f^k(x))$ for every $k$. By assumption
$u_i(f^{s+m}(x))\ge\varepsilon_0$. Thus,
\[
\varepsilon_0\le L^{\,j+1}u_i\big(f^{s+m-1-j}(x)\big),\qquad 0\le j\le m-1 .
\]
By \eqref{eq:rho}, we obtain $\rho\big(u_i(f^{s+m-1-j}x)\big)\le j+1$. Since
$\rho\mapsto\delta_\rho$ is decreasing and
$$\delta_{j+1}\le\delta_1\le\Gamma_1\le\Gamma_i$$ by
\eqref{eq:Gamma} and \eqref{eq:levels}, we get
$\Delta_i\big(u_i(f^{s+m-1-j}x)\big)\ge\delta_{j+1}$. Summing over
$j=0,\dots,m-1$ we obtain $\kappa(m)$, and applying Claim \ref{cl:kappa} we
conclude the proof.
\end{proof}

Recall that $\ell(x)=i$ if $d(x,\Lambda_i)<\varepsilon_0$ and $\ell(x)=0$
otherwise, and that $\mathcal N=\ell^{-1}(0)$. Fix $N\ge1$. To each $x\in X$ we
associate its \emph{label itinerary}
\[
w(x):=\big(\ell(x),\ell(f(x)),\dots,\ell(f^{N-1}(x))\big)
\ \in\ \{0,1,\dots,n+1\}^N.
\]
A time $0\le j<N$ is said to be \emph{neutral} if $\ell(f^j(x))=0$, that is, if
$f^j(x)\in\mathcal N$. For $x\in X$ and $N\in\mathbb N$, define
\[
G_N(x):=\#\{0\le k<N:\ f^kx\in\mathcal N\}
\]
the number of neutral times of $x$ within its orbit arc of length $N$. A
\emph{gap} is a maximal run of consecutive neutral times, and a \emph{block of
phase $i$} is a maximal run of consecutive times with label
$i\in\{1,\dots,n+1\}$. By Proposition \ref{prop:label} a block
of phase $i$ is never immediately followed by a block of
a different phase $j$. Hence blocks and gaps alternate, and
$w(x)$ can be written uniquely as
\begin{equation}\label{eq:itin}
w(x)=0^{g_0}\,i_1^{m_1}\,0^{g_1}\,i_2^{m_2}\,0^{g_2}\cdots i_k^{m_k}\,0^{g_k},
\end{equation}
where $k\ge0$ is the number of blocks, $i_p\in\{1,\dots,n+1\}$
is the phase of the $p$-th block and $m_p\ge1$ its length, and $g_q$ is the
length of the $q$-th gap. Observe that $g_1,\dots,g_{k-1}\ge1$ and
$g_0,g_k\ge0$. In particular
\begin{equation}\label{eq:lengths}
\sum_{p=1}^{k}m_p+\sum_{q=0}^{k}g_q=N\qquad\text{and}\qquad
\sum_{q=0}^{k}g_q=G_N(x).
\end{equation}
The $p$-th block is \emph{closed} if it is followed by a neutral time inside
$\{0,\dots,N-1\}$, i.e.\ if $p<k$, or if $p=k$ and $g_k\ge1$. Only the last block
can fail to be closed, and this happens exactly when $g_k=0$.

\begin{lemma}\label{lem:count}
For every $\beta\ge\beta_0$, there is $0<B<\infty$ such that for every $N\ge1$,
every $\theta\in[0,1]$ and every $(N,3\varepsilon_1)$-separated set
$E\subseteq\{x\in X:\ G_N(x)\ge\theta N\}$,
\[
\sum_{x\in E}e^{\beta\varphi_N(x)}\ \le\ B\,N^{D}\,e^{H(\beta)N}\,e^{-\lambda\theta N}.
\]
\end{lemma}
\begin{proof}
To begin with, write $H=H(\beta)$ and denote
\[
\sum_{x\in E}e^{\beta\varphi_N(x)}=\sum_w\Sigma(w),\qquad
\Sigma(w):=\sum_{x\in E,\ w(x)=w}e^{\beta\varphi_N(x)},
\]
and fix an itinerary $w$ as in \eqref{eq:itin}.

Let $x$ have itinerary $w$. If $j$ is a neutral time, Lemma \ref{lem:phi} gives
$\varphi(f^j(x))=-\Gamma_1$. So a gap of length $g$ contributes exactly
$-\Gamma_1g$. If $[s,s+m)$ is a block of phase $i$, Lemma \ref{lem:phi} gives
$\varphi(f^j(x))=c_i-\Delta_i\big(u_i(f^j(x))\big)$ for $s\le j<s+m$, so the block
contributes
\[
c_im-\sum_{j=s}^{s+m-1}\Delta_i\big(u_i(f^j(x))\big).
\]
If the block is closed, the time $s+m$ is neutral, and the Tent Lemma
\ref{lem:tent} bounds it from below by $\kappa(m)$. Adding over all pieces,
\begin{equation}\label{eq:birk}
\beta\varphi_N(x)\le\sum_{p=1}^{k}\Big(\beta c_{i_p}m_p
-\beta\kappa(m_p)\mathbf 1_{\{p\ \mathrm{closed}\}}\Big)-\beta\Gamma_1\sum_{q=0}^{k}g_q .
\end{equation}

The decomposition \eqref{eq:itin} cuts $\{0,\dots,N-1\}$ into pieces. For a piece
$\pi$ starting at time $s_\pi$ and of length $n_\pi$, put
\[
Y_\pi:=
\begin{cases}
\Lambda_i(n_\pi,\varepsilon_0), & \text{if }\pi\text{ is a block of phase }i,\\
X, & \text{if }\pi\text{ is a gap.}
\end{cases}
\]
By definition of the labels, every $x$ with itinerary $w$ satisfies
$f^{s_\pi}(x)\in Y_\pi$ for every $\pi$.

For each $\pi$ choose a maximal $(n_\pi,\varepsilon_1)$-separated set
$F_\pi\subseteq Y_\pi$. By maximality, every point of $Y_\pi$ lies in some Bowen
ball $B_{n_\pi}(z,\varepsilon_1)$ with $z\in F_\pi$. To each $x$ of itinerary $w$
assign a tuple $(z_\pi)_\pi$ with
$f^{s_\pi}(x)\in B_{n_\pi}(z_\pi,\varepsilon_1)$ for every $\pi$. If two points
$x,y$ of itinerary $w$ receive the same tuple, then
$d_{n_\pi}(f^{s_\pi}(x),f^{s_\pi}(y))<2\varepsilon_1$ for every $\pi$, hence
$d_N(x,y)<2\varepsilon_1$; since $E$ is $(N,3\varepsilon_1)$-separated, this
forces $x=y$. The assignment is therefore injective. Using \eqref{S5:counting} and \eqref{S5:countingX}, we obtain
\begin{equation}\label{eq:pieces}
\#\{x\in E:\ w(x)=w\}\le\prod_\pi\#F_\pi\le
\prod_{p=1}^{k}C\,m_p^{D}e^{h_{i_p}m_p}\cdot\prod_{q=0}^{k}C'g_q^{D}e^{Rg_q},
\end{equation}
with the convention that a factor equals $1$ when the corresponding length is $0$.
Here we used that the constants $C$, $D$ and $\varepsilon_1$ of
\eqref{S5:counting} were taken common to all the sets $\Lambda_i$.

Combining \eqref{eq:birk} and \eqref{eq:pieces},
\[
\Sigma(w)\le\prod_{p=1}^{k}C\,m_p^{D}e^{(h_{i_p}+\beta c_{i_p})m_p}
e^{-\beta\kappa(m_p)\mathbf 1_{\{p\ \mathrm{closed}\}}}
\cdot\prod_{q=0}^{k}C'g_q^{D}e^{(R-\beta\Gamma_1)g_q}.
\]
We now use three elementary facts.
\begin{enumerate}
\item[(a)] $h_i+\beta c_i\le H$ for every $i=1,\dots,n+1$, by
the definition  of $H$.
\item[(b)] $R-\beta\Gamma_1\le H-2\lambda$. Indeed, $\beta\ge\beta_0$ and
$\Gamma_1\ge(R+2\lambda)/\beta_0$ give $\beta\Gamma_1\ge R+2\lambda$, so
$R-\beta\Gamma_1\le-2\lambda\le H-2\lambda$ because $H>0$.
\item[(c)] $e^{-\beta\kappa(m)}\le e^{-\beta_0\kappa(m)}$, because
$\kappa(m)\ge0$ and $\beta\ge\beta_0$.
\end{enumerate}
By (a) and (b), each unit of time contributes at most $e^{H}$, and each neutral
unit of time contributes an extra factor $e^{-2\lambda}$. Since the lengths of
all pieces add up to $N$ by \eqref{eq:lengths}, the factors of the form
$e^{H\cdot(\mathrm{length})}$ multiply to exactly $e^{HN}$. Next we split
$e^{-2\lambda g}=e^{-\lambda g}\cdot e^{-\lambda g}$ and collect one of the two
copies over all gaps: by \eqref{eq:lengths} this produces $e^{-\lambda G_N(x)}$,
which is at most $e^{-\lambda\theta N}$ because $x\in E$. We arrive at
\begin{equation}\label{eq:W}
\Sigma(w)\le e^{HN}e^{-\lambda\theta N}W(w),\qquad
W(w):=\prod_{p\ \mathrm{closed}}a(m_p)\cdot
\prod_{p\ \mathrm{not\ closed}}C\,m_p^{D}\cdot\prod_{q=0}^{k}b(g_q),
\end{equation}
where
\[
a(m):=C\,m^{D}e^{-\beta_0\kappa(m)},\qquad
b(g):=C'g^{D}e^{-\lambda g}\ (g\ge1),\qquad b(0):=1 .
\]

By \eqref{eq:W} it remains to prove that $\sum_wW(w)\le BN^{D}$. Recall that
$S_*=\sum_{m\ge1}a(m)$, and set
\[
\sigma:=\sum_{g\ge1}b(g),\qquad
\Theta:=(n+1)S_*\sigma .
\]
By Claim \ref{cl:kappa}, $S_*<\infty$; by the choice \eqref{eq:lambda} of
$\lambda$, $\Theta<\frac12$, so that $\sum_{k\ge0}\Theta^k\le2$.

An itinerary is determined by the number $k$ of blocks, their phases
$i_1,\dots,i_k$, and the lengths $m_p$ and
$g_q$. All weights being non-negative, we may drop the constraint
\eqref{eq:lengths} and let the lengths vary freely, which can only increase the
sum. We distinguish two cases.

Assume first that all blocks are closed. In this case
$W(w)=b(g_0)\prod_{p=1}^{k}a(m_p)b(g_p)$. Summing over $g_0\ge0$, and over
$i_p\in\{1,\dots,n+1\}$, $m_p\ge1$ and $g_p\ge1$ for
$p=1,\dots,k$,
\[
\sum W(w)\le(1+\sigma)\sum_{k\ge0}\big((n+1)S_*\sigma\big)^k
=(1+\sigma)\sum_{k\ge0}\Theta^k\le2(1+\sigma).
\]
For the case the last block is not closed, we have
$$W(w)=b(g_0)\prod_{p=1}^{k-1}a(m_p)b(g_p)\cdot C\,m_k^{D}.$$ Notice that here we do not sum
over $m_k$. Indeed,  once the other lengths are fixed, $m_k$ is determined by
\eqref{eq:lengths}, and in any case $m_k\le N$. Taking into account the
$n+1$ choices of $i_k$,
\[
\sum W(w)\le(1+\sigma)\cdot(n+1)CN^{D}\sum_{k\ge1}\Theta^{k-1}
\le2(n+1)C(1+\sigma)N^{D}.
\]
Adding the two cases, we obtain $$\sum_wW(w)\le BN^{D},  \text{ with }
B:=2(1+\sigma)\big(1+(n+1)C\big),$$ and the lemma follows from
\eqref{eq:W}.
\end{proof}

The last ingredient is a version of Katok's entropy formula at a fixed scale, and this is
the point where the entropy-expansiveness of $f$ is used.

\begin{lemma}\label{S5:katok}
Let $\mu\in\mathcal{M}^{e}_f(X)$, $0<\varepsilon<e$ and $0<\gamma<1$. If
$N_{\mu}(N,\varepsilon,\gamma)$ denotes the least number of sets of $d_N$-diameter at most
$\varepsilon$ needed to cover a set of $\mu$-measure at least $1-\gamma$, then
\[
  \liminf_{N\to\infty}\frac1N\log N_{\mu}(N,\varepsilon,\gamma)\geq h_{\mu}(f).
\]
\end{lemma}

\begin{proof}
For $\delta>0$, denote by $\widehat{N}_{\mu}(N,\delta,\gamma)$ the least number of balls of
radius $\delta$ in the metric $d_N$ needed to cover a set of $\mu$-measure at least
$1-\gamma$. Since $\mu$ is ergodic, Katok's entropy formula states that
\begin{equation}\label{S5:katokformula}
  h_{\mu}(f)=\lim_{\delta\to0}\,\liminf_{N\to\infty}\frac1N\log
  \widehat{N}_{\mu}(N,\delta,\gamma).
\end{equation}
Fix $\delta>0$ and $\eta>0$. Since $\varepsilon<e$ and $e$ is the entropy-expansive constant
of $f$, there is a constant $K=K(\delta,\eta)\geq1$ such that,
for every $x\in X$ and every $N\geq1$, the set $\{y\in X:d_N(x,y)\leq\varepsilon\}$ can be
covered by at most $K\exp(\eta N)$ balls of radius $\delta$ in the metric $d_N$. Now, if
$U\subset X$ has $d_N$-diameter at most $\varepsilon$ and $x\in U$, then
$U\subset\{y\in X:d_N(x,y)\leq\varepsilon\}$. Hence, by covering each set of $d_N$-diameter at
most $\varepsilon$ in this way, we obtain
\[
  \widehat{N}_{\mu}(N,\delta,\gamma)\leq K\exp(\eta N)\,N_{\mu}(N,\varepsilon,\gamma)
  \quad\text{for every }N\geq1.
\]
Taking logarithms, dividing by $N$, and letting $N\to\infty$, we get
\[
  \liminf_{N\to\infty}\frac1N\log N_{\mu}(N,\varepsilon,\gamma)\geq
  \liminf_{N\to\infty}\frac1N\log\widehat{N}_{\mu}(N,\delta,\gamma)-\eta.
\]
Since $\delta$ and $\eta$ were chosen arbitrarily, the result follows from
\eqref{S5:katokformula} by letting $\delta\to0$ and then $\eta\to0$.
\end{proof}

\begin{proof}[Proof of Lemma \ref{S5:key}]
First, assume $\mu$ is ergodic, $\theta:=\mu(\mathcal N)$, and fix $\varsigma>0$.
By the Birkhoff ergodic theorem applied to $\mathbf 1_{\mathcal N}$ and to
$\varphi$, together with Egorov's theorem, there are $N_0$ and a Borel set $G$ with
$\mu(G)>\frac12$ such that, for $N\ge N_0$ and $x\in G$,
$$
G_N(x)\ge(\theta-\varsigma)N\qquad\text{and}\qquad
\varphi_N(x)\ge N\Big(\int\varphi\,d\mu-\varsigma\Big).
$$
Let $E\subseteq G$ be a maximal $(N,3\varepsilon_1)$-separated subset of $G$. By
maximality the balls $B_N(x,3\varepsilon_1)$, $x\in E$, cover $G$, and each of
them has $d_N$-diameter at most $6\varepsilon_1$; since $\mu(G)>\frac12$, this
gives $\#E\ge N_\mu\big(N,6\varepsilon_1,\frac12\big)$, where
$N_\mu(N,\varepsilon,\gamma)$ denotes the least number of sets of
$d_N$-diameter at most $\varepsilon$ needed to cover a set of measure at least
$1-\gamma$. Set $\widetilde\theta:=\max\{\theta-\varsigma,0\}$. Since
$E\subset\{G_N\ge\widetilde\theta N\}$, Lemma \ref{lem:count} yields
$$
\#E\cdot\exp\Big(\beta N\Big(\int\varphi\,d\mu-\varsigma\Big)\Big)
\le\sum_{x\in E}e^{\beta\varphi_N(x)}
\le BN^{D}e^{H(\beta)N}e^{-\lambda\widetilde\theta N}.
$$
Taking logarithms, dividing by $N$, and letting $N\to\infty$, we obtain
$$
\limsup_{N\to\infty}\frac1N\log N_\mu(N,6\varepsilon_1,1/2)
+\beta\Big(\int\varphi\,d\mu-\varsigma\Big)\le H(\beta)-\lambda\widetilde\theta .
$$
Since $6\varepsilon_1<e$, Lemma~\ref{S5:katok} gives
\[
  \limsup_{N\to\infty}\frac1N\log N_{\mu}(N,6\varepsilon_1,1/2)\geq h_{\mu}(f).
\]
Hence
$$
h_\mu(f)+\beta\int\varphi\,d\mu\le H(\beta)-\lambda\theta+\beta\varsigma+\lambda\varsigma .
$$
Letting $\varsigma\to0$ gives
$h_\mu(f)+\beta\int\varphi\,d\mu\le H(\beta)-\lambda\mu(\mathcal N)$.

\emph{General case.} The three quantities $h_\bullet(f)$, $\int\varphi\,d\bullet$
and $\bullet(\mathcal N)$ are affine and integrate correctly along the ergodic
decomposition, so it suffices to integrate the ergodic estimate.
\end{proof}

\section{Two Distinct Mechanisms and Some Applications}\label{S6}

In this section, we explore the two mechanisms behind phase separation. Recall from our
previous discussions that a phase-separation interval $J=[b,c]$ of a potential $\varphi$ may
appear in two different ways. Either there are ergodic measures whose averages of $\varphi$
lie in $(b,c)$, but all of them carry an entropy deficit, or there is no ergodic measure at
all with average in $(b,c)$. We begin by briefly discussing an example of the second
situation, due to D\'iaz, Gelfert and Rams. Next, we prove Theorem \ref{thm:mechanisms}. After that, we
give some applications of our results to subshifts and to diffeomorphisms and, finally, we
apply Theorem \ref{thm:separation} to the Ising model on $\mathbb{Z}^d$.

\subsection{Phase separation of gap type}
\label{S6:DGR}
As a motivation for Theorem \ref{thm:mechanisms}, we shall discuss an examples introduced in \cite{DGR11} (see also \cite{DGR14}). We are not going to perform the whole construction presented there, but we recall
the features that are needed for our purposes instead. The system is a step skew product map
$F(x,y)=(\varPhi(x),f_i(y))$, where $\varPhi$ is a planar diffeomorphism having a horseshoe $\Gamma$ which is conjugated to the full
shift on the symbols $\{0,1,2\}$ and $f_0,f_1,f_2\colon[0,1]\to[0,1]$ are $C^1$ injective maps.
The maps $f_0$ and $f_2$ are increasing and share a repelling fixed point at $0$, while $f_0$
also has an attracting fixed point at $1$. The map $f_1$ is decreasing and satisfies
$f_1(1)=0$. Let us denote $\tau_0=f_0'(0)>1$, $\tau_2=f_2'(0)>1$, $\lambda_0=f_0'(1)\in(0,1)$ and
\[
  \tau_-=\min\{\tau_0,\tau_2\},\qquad\tau_+=\max\{\tau_0,\tau_2\}.
\]
The maximal invariant set $\Lambda$ of $F$ is transitive and partially hyperbolic, with a
one-dimensional central bundle $E^c$. We consider the
geometric potential
\[
  \varphi=-\log\|dF|_{E^c}\|,\quad\text{so that}\quad \int\varphi\,d\mu=-\chi_c(\mu),
\]
where $\chi_c(\mu)$ denotes the central Lyapunov exponent of $\mu$. We first, observe that the entropy map of $F|_{\Lambda}$ is upper semi-continuous, because $F$ is entropy-expansive (see \cite{DFPV12}).
The phase separation comes from a gap in the central spectrum.  Precisely, by \cite[Corollary 5.1]{DGR11} there is
$\widetilde{\tau}\in(1,\tau_-)$ such that
\[
  \chi_c(\mu)\in[\log\lambda_0,\log\widetilde{\tau}\,]\cup[\log\tau_-,\log\tau_+]
  \quad\text{for every }\mu\in\mathcal{M}^{e}_F(\Lambda).
\]
So, if we set $b=-\log\tau_-$ and $c=-\log\widetilde{\tau}$, then $b<c$ and no ergodic measure
has its average of $\varphi$ in $(b,c)$. Since $\operatorname{Dom}(I_{\varphi})$ is an interval, we
obtain $[b,c]\subset\operatorname{Dom}(I_{\varphi})$.

We conclude that $J=[b,c]$ is a phase-separation interval for $\varphi$, because the condition
in Definition \ref{def:separation} is satisfied by vacuity. In particular, $J$ is of gap type.
Therefore, Theorem \ref{thm:separation} gives a first-order phase transition for $\varphi$, whose pure
phases have central exponents on both sides of the gap. This recovers the lack of
differentiability obtained in \cite[Theorem 1]{DGR11}. In \cite{DGR14} the same authors
construct examples whose central spectrum has any prescribed number of gaps, and the
previous argument applies to each one of them.

\subsection{Proof of Theorem \ref{thm:mechanisms}}\label{S6:proofC}
In the previous example, the gap forces the ergodic measures to split into two separated
families. We now show that this is always the case for phase separation of gap type, and that
such a splitting may occur for transitive systems and locally constant potentials.

\begin{proof}[Proof of Theorem \ref{thm:mechanisms}]
We shall prove each item separately.

\vspace{0.1in}
\noindent\textit{\textbf{Proof of Item (1):}}
Let $J=[b,c]$ be a phase-separation interval of gap type for a continuous potential
$\varphi$. By definition, the sets
\[
  \mathcal{A}=\left\{\nu\in\mathcal{M}^{e}_f(X):\int\varphi\,d\nu\leq b\right\}
  \quad\text{and}\quad
  \mathcal{B}=\left\{\nu\in\mathcal{M}^{e}_f(X):\int\varphi\,d\nu\geq c\right\}
\]
are disjoint and cover $\mathcal{M}^{e}_f(X)$. By the continuity of the map
$\nu\mapsto\int\varphi\,d\nu$, both of them are closed in $\mathcal{M}^{e}_f(X)$. To conclude that $\SM_f^e(X)$ is disconnected we just need to show that both $\SA$ and $\SB$ are non-empty sets. For this sake, fix $\alpha\in(b,c)$. Since
$J\subset\operatorname{Dom}(I_{\varphi})$, there is $\mu\in\mathcal{M}_f(X)$ with
$\int\varphi\,d\mu=\alpha$. Let $\xi$ be the ergodic decomposition of $\mu$. If $\mathcal{A}$
were empty, then we would have
\[
  \alpha=\int\left(\int\varphi\,d\nu\right)d\xi(\nu)\geq c,
\]
which is a contradiction. Analogously, $\mathcal{B}$ is non-empty. Consequently,
$\mathcal{M}^{e}_f(X)$ is disconnected.

Now, assume that $\mathcal{M}^{e}_f(X)$ is connected and let $J$ be a phase-separation interval
of a continuous potential $\varphi$. The set
\[
  \mathcal{E}=\left\{\int\varphi\,d\nu:\nu\in\mathcal{M}^{e}_f(X)\right\}
\]
is connected, that is, it is an interval. Moreover, if $\int\varphi\,d\mu=\alpha_{\min}$, then almost every ergodic component of
$\mu$ has average $\alpha_{\min}$. Hence, $\alpha_{\min}\in\mathcal{E}$ and, analogously,
$\alpha_{\max}\in\mathcal{E}$. Therefore,
$J\subset\mathcal{E}=\operatorname{Dom}(I_{\varphi})$, i.e., $J$ is of deficit type. Finally,
if $\mathcal{M}^{e}_f(X)$ is dense in $\mathcal{M}_f(X)$, then $\mathcal{M}^{e}_f(X)$ is
connected by \cite{LOS}. This is the case for systems with the specification property, and the proof of item (1) is complete.

\vspace{0.1in}
\noindent\textit{\textbf{Proof of Item (2):}}  We need  to construct a transitive subshift displaying a phase separation of gap type. To begin with, let $A=\{0,1,2,3\}$ and consider the following two disjoint
subshifts
$$
  Y_1:=\{0,1\}^{\mathbb{Z}},\qquad
  Y_2:=\{y\in\{2,3\}^{\mathbb{Z}}:33\notin\mathcal{L}(y)\}.
$$
Notice that 
$$
  h_1:=h(\sigma|_{Y_1})=\log2\quad\text{and}\quad
  h_2:=h(\sigma|_{Y_2})=\log\tfrac{1+\sqrt5}{2}.
$$
Thus, $h_1>h_2>0$. We define a sequence of words $(Z_k)_{k\geq1}$ inductively. Set $Z_1:=0$ and,
once $Z_k$ is defined, choose words $W_k\in\mathcal{L}(Y_1)$ and $V_k\in\mathcal{L}(Y_2)$
containing every word of $\mathcal{L}_k(Y_1)$, respectively of $\mathcal{L}_k(Y_2)$, as a
subword, and satisfying
\[
  |W_k|\geq k|Z_k|\quad\text{and}\quad |V_k|\geq k|Z_k|.
\]
Such words exist because $Y_1$ and $Y_2$ are transitive. Then we put
\begin{equation}\label{S6:Zk}
  Z_{k+1}:=Z_kW_kV_kW_kZ_k.
\end{equation}
Let $X$ be the set of points $x\in A^{\mathbb{Z}}$ such that every finite subword of $x$ is a
subword of some $Z_k$. By definition, $X$ is closed and shift-invariant. Moreover, each $Z_k$
is a prefix and a suffix of every $Z_m$, with $m\geq k$, and hence \eqref{S6:Zk} implies that
$Z_k$ appears inside the words $Z_{m+1}$ arbitrarily far from their extremes. By compactness,
$Z_k\in\mathcal{L}(X)$. So, $X$ is a subshift and $\mathcal{L}(X)$ is formed by the subwords of
the words $Z_k$.

As before, we call junction a pair of consecutive coordinates lying in different ones of the
sets $\{0,1\}$ and $\{2,3\}$.

\begin{lemma}\label{S6:subshift}
The subshift $X$ is transitive and contains $Y_1\cup Y_2$. In addition,
\[
  \mathcal{M}_{\sigma}(X)=\mathcal{M}_{\sigma}(Y_1\cup Y_2)\quad\text{and}\quad
  \mathcal{M}^{e}_{\sigma}(X)=\mathcal{M}^{e}_{\sigma}(Y_1)\cup\mathcal{M}^{e}_{\sigma}(Y_2).
\]
In particular, $h(\sigma|_X)=\log2$.
\end{lemma}

\begin{proof}
Every word of $\mathcal{L}(Y_1)$ and of $\mathcal{L}(Y_2)$ is a subword of some $Z_k$, and thus
$Y_1\cup Y_2\subset X$. To see that $X$ is transitive, let $u,v\in\mathcal{L}(X)$. For $k$ large
enough, both $u$ and $v$ are subwords of $Z_k$. Since $Z_k$ appears twice in $Z_{k+1}$, there is
a word $w$ such that $uwv\in\mathcal{L}(X)$. This proves the transitivity of $X$.

\begin{claim}\label{S6:frequency}
For every $\mu\in\mathcal{M}_{\sigma}(X)$, $\mu$-almost every point of $X$ has no junctions.
\end{claim}

\begin{proof}
Fix $k\geq1$. By \eqref{S6:Zk} and induction, for every $m>k$ we can write
\[
  Z_m=Z_kU_1Z_kU_2\cdots Z_kU_rZ_k,
\]
where each $U_i$ is of the form $W_jV_jW_j$, for some $j\geq k$. In particular,
$|U_i|\geq3k|Z_k|$. Since every $Z_k$ begins and ends with the symbol $0$, the junctions of
$Z_m$ are contained either in one of the copies of $Z_k$, which have less than $|Z_k|$
junctions each, or in one of the words $U_i$, which have exactly two junctions each. Now, let
$w$ be a subword of $Z_m$ with length $n$ and let $q$ be the number of copies of $Z_k$ that $w$
meets. Then $w$ contains at least $q-1$ of the words $U_i$ and meets at most $q+1$ of them.
Hence,
\[
  3k|Z_k|(q-1)\leq n\quad\text{and}\quad
  \#\{\text{junctions of }w\}\leq q|Z_k|+2(q+1).
\]
Since every word of $\mathcal{L}(X)$ is a subword of some $Z_m$ with $m>k$, by making
$n\to\infty$ we conclude that the frequency of junctions along the orbit of any $x\in X$ is at
most
\[
  \frac{|Z_k|+2}{3k|Z_k|}\leq\frac1k.
\]
As $k$ was chosen arbitrarily, this frequency is zero. By the Birkhoff ergodic theorem, the set
of points $x\in X$ with a junction at the coordinates $(x_0,x_1)$ has zero $\mu$-measure for
every $\mu\in\mathcal{M}_{\sigma}(X)$. By the invariance of $\mu$, the claim follows.
\end{proof}

If $x\in X$ has no junctions, then either $x\in\{0,1\}^{\mathbb{Z}}=Y_1$ or
$x\in\{2,3\}^{\mathbb{Z}}$. In the second case we have $x\in Y_2$, because the word $33$ does not
appear in the words $Z_k$. So, Claim~\ref{S6:frequency} gives $\mu(Y_1\cup Y_2)=1$ for every
$\mu\in\mathcal{M}_{\sigma}(X)$. The converse inclusion is clear, and the statement about ergodic
measures follows since $Y_1$ and $Y_2$ are disjoint and invariant. The entropy identity is the
variational principle.
\end{proof}

Let $X$ be the subshift given by Lemma~\ref{S6:subshift} and define the locally constant
potential
\[
  \varphi(x):=
  \begin{cases}
    0,& x_0\in\{0,1\},\\
    1,& x_0\in\{2,3\}.
  \end{cases}
\]
Since $\sigma|_X$ is expansive, its entropy map is upper semicontinuous. By
Lemma~\ref{S6:subshift}, one has $\int\varphi\,d\mu\in\{0,1\}$ for every
$\mu\in\mathcal{M}^{e}_{\sigma}(X)$, and both values are attained. Therefore,
$\operatorname{Dom}(I_{\varphi})=[0,1]$ and no ergodic measure has its average of $\varphi$ in
$(0,1)$. So, $[0,1]$ is a phase-separation interval of gap type for $\varphi$ and, by
Theorem \ref{thm:separation}, $\varphi$ has a first-order phase transition.

To compute the pressure function, let $\mu\in\mathcal{M}_{\sigma}(X)$ satisfy
$\int\varphi\,d\mu=\alpha$. By Lemma~\ref{S6:subshift}, we can write
$\mu=(1-\alpha)\mu'+\alpha\mu''$, with $\mu'\in\mathcal{M}_{\sigma}(Y_1)$ and
$\mu''\in\mathcal{M}_{\sigma}(Y_2)$. Hence, the affinity of the entropy map and the variational
principle on $Y_1$ and on $Y_2$ give
\[
  I_{\varphi}(\alpha)=(1-\alpha)\log2+\alpha\log\tfrac{1+\sqrt5}{2}
  \quad\text{for every }\alpha\in[0,1].
\]
By Lemma \ref{lemma_charach_interval}, $P(t)$ is the supremum of the affine function
$\alpha\mapsto I_{\varphi}(\alpha)+t\alpha$ over $[0,1]$, which is attained at $\alpha=0$ or at
$\alpha=1$. Consequently,
\[
  P(t)=\max\left\{\log2,\ \log\tfrac{1+\sqrt5}{2}+t\right\}
  \quad\text{for every }t\in\mathbb{R}.
\]
In particular, the phase transition occurs at $t_0=\log2-\log\frac{1+\sqrt5}{2}$ and
$\partial P(t_0)=[0,1]$. The proof of Theorem \ref{thm:mechanisms} is complete.
\end{proof}

\subsection{Applications}\label{S6:applications}
Now we give some applications of Theorem \ref{thm:main}. To apply this theorem, we need to find
pairwise disjoint sharply isolated sets with distinct positive entropies. We start with a
criterion for sharp isolation, which will be used for subshifts and for diffeomorphisms. Let
$f\colon X\to X$ be a homeomorphism of a compact metric space and let $\Lambda\subset X$ be a
compact invariant set. We say that $f|_{\Lambda}$ has the shadowing property if for every
$\varepsilon>0$ there is $\delta>0$ such that, for every sequence $(x_k)_{k\in\mathbb{Z}}$ in
$\Lambda$ satisfying $d(f(x_k),x_{k+1})<\delta$ for every $k\in\mathbb{Z}$, there is
$y\in\Lambda$ with $d(f^k(y),x_k)<\varepsilon$ for every $k\in\mathbb{Z}$. As in Section 5, we
write $d_n(x,y)=\max_{0\leq j<n}d(f^j(x),f^j(y))$.

\begin{lemma}\label{S6:criterion}
Assume that $\Lambda$ satisfies the following conditions:
\begin{enumerate}
  \item[(a)] there is $r>0$ such that, if the orbits of $x$ and $y$ are contained in the
  $r$-neighbourhood of $\Lambda$ and $d(f^k(x),f^k(y))<r$ for every $k\in\mathbb{Z}$, then
  $x=y$;
  \item[(b)] $f|_{\Lambda}$ has the shadowing property;
  \item[(c)] $f|_{\Lambda}$ is a factor of a subshift of finite type $\Sigma$ with
  $h(\Sigma)=h_{\mathrm{top}}(f|_{\Lambda})$.
\end{enumerate}
Then $\Lambda$ is sharply isolated.
\end{lemma}

\begin{proof}
Fix $0<\varepsilon_1<r$ and let $\delta>0$ be given by the shadowing property for
$\varepsilon_1/8$. By the uniform continuity of $f$, we can choose
$0<\varepsilon_0<\min\{\varepsilon_1/8,\delta/2\}$ such that $d(f(x),f(y))<\delta/2$ whenever
$d(x,y)<\varepsilon_0$.

\begin{claim}\label{S6:shadow}
For every $n\geq1$ and every $x\in\Lambda(n,\varepsilon_0)$, there is $y\in\Lambda$ such that
$d_n(x,y)<\varepsilon_1/4$.
\end{claim}

\begin{proof}
For each $0\leq k<n$, take $x_k\in\Lambda$ with $d(f^k(x),x_k)<\varepsilon_0$. By the choice of
$\varepsilon_0$, for $0\leq k<n-1$ we have
\[
  d(f(x_k),x_{k+1})\leq d(f(x_k),f^{k+1}(x))+d(f^{k+1}(x),x_{k+1})
  <\frac{\delta}{2}+\varepsilon_0<\delta.
\]
We complete this sequence by setting $x_k=f^k(x_0)$ for $k<0$ and $x_k=f^{k-n+1}(x_{n-1})$ for
$k\geq n$. By the choice of $\delta$, there is $y\in\Lambda$ with
$d(f^k(y),x_k)<\varepsilon_1/8$ for every $k\in\mathbb{Z}$. Hence,
$d_n(x,y)<\varepsilon_0+\varepsilon_1/8<\varepsilon_1/4$ and the claim is proved.
\end{proof}

Let us see that $\Lambda$ is isolated. If $d(f^k(x),\Lambda)<\varepsilon_0$ for every
$k\in\mathbb{Z}$, then by arguing as in Claim~\ref{S6:shadow} with a sequence
$(x_k)_{k\in\mathbb{Z}}$ satisfying $d(f^k(x),x_k)<\varepsilon_0$ for every $k\in\mathbb{Z}$, we
find $y\in\Lambda$ such that $d(f^k(x),f^k(y))<\varepsilon_1/4<r$ for every $k\in\mathbb{Z}$. By
condition (a), $x=y\in\Lambda$.

Next, let us estimate $S(n,\varepsilon_1,\Lambda(n,\varepsilon_0))$. Let
$E\subset\Lambda(n,\varepsilon_0)$ be $(n,\varepsilon_1)$-separated and let $F\subset\Lambda$ be a
maximal $(n,\varepsilon_1/4)$-separated subset of $\Lambda$. By Claim~\ref{S6:shadow} and the
maximality of $F$, for each $x\in E$ there is $z(x)\in F$ with $d_n(x,z(x))<\varepsilon_1/2$. If
$z(x)=z(x')$, then $d_n(x,x')<\varepsilon_1$ and thus $x=x'$. Therefore, $\#E\leq\#F$, that is,
\begin{equation}\label{S6:reduction}
  S(n,\varepsilon_1,\Lambda(n,\varepsilon_0))\leq S(n,\varepsilon_1/4,\Lambda)
  \quad\text{for every }n\geq1.
\end{equation}
Finally, let $\pi\colon\Sigma\to\Lambda$ be the factor map given by condition (c). By the uniform
continuity of $\pi$, there is $m\geq1$ such that $d(\pi(\omega),\pi(\omega'))\leq\varepsilon_1/4$
whenever $\omega$ and $\omega'$ coincide on $[-m,m]$. So, if $\pi(\omega)$ and $\pi(\omega')$ are
$(n,\varepsilon_1/4)$-separated, then $\omega$ and $\omega'$ do not coincide on $[-m,n+m)$. Hence,
\[
  S(n,\varepsilon_1/4,\Lambda)\leq\#\mathcal{L}_{n+2m}(\Sigma)
  \leq C\,n^{D}e^{h(\Sigma)n}=C\,n^{D}e^{h_{\mathrm{top}}(f|_{\Lambda})n}
  \quad\text{for every }n\geq1,
\]
for suitable constants $C\geq1$ and $D\geq0$, by the Perron--Frobenius theorem. Combining this
estimate with \eqref{S6:reduction}, we conclude that $\Lambda$ is sharply isolated.
\end{proof}

\begin{lemma}\label{S6:pieces}
The following sets are sharply isolated:
\begin{enumerate}
  \item any subshift of finite type $Y$ contained in a subshift $X$;
  \item any hyperbolic set $\Lambda$ of a $C^1$ diffeomorphism which either is locally maximal,
  or is such that $f|_{\Lambda}$ is conjugate to a subshift of finite type.
\end{enumerate}
\end{lemma}

\begin{proof}
We just need to verify the conditions of Lemma~\ref{S6:criterion}. In item (1), condition (a)
holds because $\sigma|_X$ is expansive, condition (b) holds because subshifts of finite type have
the shadowing property \cite{Wal78}, and condition (c) is trivial.

In item (2), condition (a) holds because every hyperbolic set has a neighbourhood $U$ such that
the set of points whose orbits are contained in $U$ is hyperbolic, and hence expansive
\cite[Section 6.4]{KH}. If $f|_{\Lambda}$ is conjugate to a subshift of finite type, then
conditions (b) and (c) follow as in item (1), since the shadowing property is invariant under
conjugacies. If $\Lambda$ is locally maximal, then (b) is the shadowing lemma, and (c)
follows from the existence of Markov partitions, since $f|_{\Lambda}$ is a finite-to-one factor of
the associated subshift of finite type \cite[Chapter 3]{BowLNM}, \cite[Chapter 18]{KH}.
\end{proof}

\subsubsection{Subshifts}\label{S6:symbolic}
We begin by considering symbolic systems. Let $\mathcal{A}$ be a finite alphabet and let
$\mathcal{A}^{\mathbb{Z}}$ be endowed with the metric
\[
  d(x,y)=2^{-n},\quad\text{where }n=\min\{|i|:x_i\neq y_i\}.
\]
One advantage of considering subshifts is that the nature of the metric $d$ makes them
naturally Lipschitz with $L=2$ and expansive, and hence entropy-expansive. So, we only need to
find the pieces.

\begin{lemma}\label{S6:SFT}
Let $Y$ be a subshift of finite type with $h(Y)>0$. Then, for every $n\geq1$, there are pairwise
disjoint transitive subshifts of finite type $\Lambda_1,\dots,\Lambda_{n+1}\subset Y$ such that
\[
  h(\Lambda_1)>h(\Lambda_2)>\cdots>h(\Lambda_{n+1})>0.
\]
\end{lemma}

\begin{proof}
Up to a conjugacy, we can assume that $Y$ is the edge shift of a finite directed graph
$G$, i.e., the points of $Y$ are the bi-infinite paths on $G$. Since $h(Y)>0$, by passing to a
strongly connected component of $G$ with positive entropy, we can also assume that $G$ is strongly
connected. Then $G$ is not a cycle, and there is a vertex $v$ of $G$ which is the starting
point of two distinct edges. By completing these edges to paths that return to $v$ for the first
time, we obtain two distinct loops $a$ and $b$ based at $v$ and which do not visit $v$ in between.

For each $p\geq1$, let $Y_p\subset Y$ be the set of bi-infinite paths that are concatenations of
the loops $a^pb$ and $a^{p+1}b$. Since $a$ and $b$ are first return loops, the decomposition of a
point of $Y_p$ into copies of $a$ and $b$ is determined by its visits to $v$. Hence, whether a
path belongs to $Y_p$ can be decided by looking at its subwords of a fixed length, that is, $Y_p$ is a
subshift of finite type. It is transitive, because the loops can be freely concatenated.
Moreover, $Y_p\cap Y_q=\emptyset$ if $|p-q|\geq2$, since between two consecutive copies of $b$ any
point of $Y_p$ has either $p$ or $p+1$ copies of $a$.

Let us estimate the entropy of $Y_p$. Denote by $\ell_p$ the length of $a^pb$. On one hand, a word
of length $N$ in $\mathcal{L}(Y_p)$ is determined by the position of its first visit to the
beginning of a loop $a^pb$ or $a^{p+1}b$, and by the choice of at most $N/\ell_p+2$ of these loops.
On the other hand, the $2^k$ concatenations of $k$ of these loops give rise to $2^k$ distinct
words of length $k\ell_{p+1}$. Consequently,
\[
  \frac{\log2}{\ell_{p+1}}\leq h(Y_p)\leq\frac{\log2}{\ell_p}.
\]
In particular, $h(Y_{p+2})\leq\frac{\log2}{\ell_{p+2}}<\frac{\log2}{\ell_{p+1}}\leq h(Y_p)$ for
every $p\geq1$. Therefore, the sets $\Lambda_i:=Y_{2i}$, with $i=1,\dots,n+1$, satisfy the desired
properties.
\end{proof}

With these results, we can state the first main result of this subsection.

\begin{theorem}\label{S6:thmsymbolic}
Let $X\subset\mathcal{A}^{\mathbb{Z}}$ be a subshift containing a subshift of finite type with
positive entropy. Then, for every $n\geq1$ and every $0<\beta_0<\beta_1<\cdots<\beta_n$, there is a
continuous potential $\varphi$ on $X$ satisfying items (1)--(3) of Theorem \ref{thm:main}, where the sets
$\Lambda_1,\dots,\Lambda_{n+1}$ are transitive subshifts of finite type. In particular, exactly two
pure phases coexist at each $\beta_i$.
\end{theorem}

\begin{proof}
Let $\Lambda_1,\dots,\Lambda_{n+1}$ be given by Lemma~\ref{S6:SFT}. By item (1) of
Lemma~\ref{S6:pieces}, these sets are sharply isolated in $X$. So, the result follows from
Theorem \ref{thm:main}. The last assertion holds because every transitive subshift of finite type has a
unique measure of maximal entropy \cite{Par64}.
\end{proof}

\begin{corollary}\label{S6:examples}
The conclusion of Theorem~\ref{S6:thmsymbolic} holds for the following subshifts:
\begin{enumerate}
  \item[(a)] subshifts of finite type with positive entropy;
  \item[(b)] $S$-gap shifts with $\#S\geq2$;
  \item[(c)] $\beta$-shifts, with $\beta>1$;
  \item[(d)] infinite coded systems and, in particular, infinite irreducible sofic shifts.
\end{enumerate}
\end{corollary}

\begin{proof}
Item (a) is immediate. For item (b), recall that the $S$-gap shift $X_S\subset\{0,1\}^{\mathbb{Z}}$
is generated by the sequences in which the number of zeros between two consecutive ones belongs
to $S$. If $s_1,s_2\in S$ are distinct and $S'=\{s_1,s_2\}$, then the set of sequences whose
consecutive ones are separated by either $s_1$ or $s_2$ zeros is a subshift of finite type contained
in $X_S$. Its entropy is positive, because its points are the free concatenations of two words of
different lengths, both of them having a single symbol $1$.

To prove item (c), let $d_1d_2d_3\dots$ be the quasi-greedy expansion of $1$ in base $\beta$.
Recall that $x$ belongs to the $\beta$-shift if and only if $x_kx_{k+1}\dots\preceq d_1d_2\dots$ in
the lexicographic order, for every $k\in\mathbb{Z}$. We have $d_1\geq1$ and there are infinitely
many non-zero digits $d_i$. Fix $N\geq2$ such that at least one of the digits $d_2,\dots,d_N$ is
non-zero. Then any sequence of zeros and ones whose consecutive ones are separated by $N$ or $N+1$
zeros satisfies the above condition. So, the $\beta$-shift contains the subshift of finite type
obtained in item (b) for $S'=\{N,N+1\}$.

Finally, a coded system contains an increasing sequence of irreducible subshifts of finite type
whose union is dense, and irreducible sofic shifts are coded \cite[Section 13.5]{LM}. If the system
is infinite, then these subshifts of finite type cannot be all periodic orbits, and hence some of
them has positive entropy.
\end{proof}

When $X$ is a transitive subshift of finite type, the ergodic measures are dense in
$\mathcal{M}_{\sigma}(X)$ \cite{Sigmund70}. So, by Theorem \ref{thm:mechanisms}, all the phase-separation intervals
obtained above are of deficit type. In this case, the potential $\varphi$ cannot be H\"older
continuous, since H\"older potentials have a unique equilibrium state \cite{BowLNM}. This is in
contrast with item (2) of Theorem \ref{thm:mechanisms}, where the potential is locally constant.

\begin{remark}\label{S6:minimal}
Some hypothesis on the subshift cannot be dispensed with. Indeed, a subshift $X$ contains two
disjoint non-empty closed invariant subsets if and only if it has two distinct minimal subsets,
because every closed invariant set contains a minimal one, and distinct minimal sets are disjoint.
In particular, the mechanism of Theorem \ref{thm:main} cannot be run in any minimal subshift, however
large its entropy, such as the ones of Hahn--Katznelson \cite{HK} and Grillenberger \cite{Gri}. Since
minimal subshifts are transitive, transitivity together with positive entropy is not sufficient.
\end{remark}

\subsubsection{Horseshoes}\label{S6:horseshoes}
We now transplant the mechanism to diffeomorphisms. Here $M$ denotes a compact manifold and
$f\colon M\to M$ denotes a $C^1$ diffeomorphism. The next result is the geometric counterpart of
Lemma~\ref{S6:SFT}.

\begin{proposition}\label{S6:disjoint}
Assume that $f$ has a hyperbolic periodic point with a transverse homoclinic intersection. Then, for
every $n\geq1$, there are pairwise disjoint hyperbolic sets
$\Lambda_1,\dots,\Lambda_{n+1}\subset M$ such that each $f|_{\Lambda_i}$ is conjugate to a transitive
subshift of finite type and
\[
  h_{\mathrm{top}}(f|_{\Lambda_1})>h_{\mathrm{top}}(f|_{\Lambda_2})>\cdots>
  h_{\mathrm{top}}(f|_{\Lambda_{n+1}})>0.
\]
\end{proposition}

\begin{proof}
Let $p$ be a hyperbolic periodic point with period $\kappa$ and let $z\neq p$ be a transverse
intersection between $W^s(p)$ and $W^u(p)$. The set $K=O(p)\cup O(z)$ is compact, invariant and
hyperbolic \cite[Section 6.5]{KH}. Besides, the points of $O(z)$ are isolated in $K$, and hence
$\rho:=d(z,K\setminus\{z\})>0$.

Let us fix some constants. Take $0<\eta<\rho/2$ such that the set of points whose orbits are
contained in the closed $\eta$-neighbourhood of $K$ is hyperbolic, and such that two of
its points $x$ and $y$ coincide if $d(f^k(x),f^k(y))\leq2\eta$ for every $k\in\mathbb{Z}$. By the
shadowing lemma, there is $\delta>0$ such that for any sequence
$(y_k)_{k\in\mathbb{Z}}$ in $K$ with $d(f(y_k),y_{k+1})<\delta$ for every $k\in\mathbb{Z}$, there is
$x\in M$ satisfying
\begin{equation}\label{S6:tracing}
  d(f^k(x),y_k)\leq\eta\quad\text{for every }k\in\mathbb{Z}.
\end{equation}
Moreover, by the choice of $\eta$, such $x$ is unique. Finally, since $f^{j\kappa}(z)\to p$ when
$j\to\pm\infty$, we can fix a multiple $T$ of $\kappa$ such that $d(f^{T}(z),p)<\delta/2$ and
$d(f^{-T}(z),p)<\delta/2$.

Now, consider the two finite sequences of points of $K$
\[
  a=\bigl(p,f(p),\dots,f^{\kappa-1}(p)\bigr)\quad\text{and}\quad
  b=\bigl(f^{-T}(z),\dots,z,\dots,f^{T-1}(z)\bigr).
\]
Both of them begin at a point $\delta/2$-close to $p$, and the image under $f$ of their last points
is $\delta/2$-close to $p$. So, any bi-infinite concatenation of copies of $a$ and $b$ is a
sequence $(y_k)_{k\in\mathbb{Z}}$ in $K$ satisfying $d(f(y_k),y_{k+1})<\delta$ for every
$k\in\mathbb{Z}$. Let us see $a$ and $b$ as two loops, with lengths $\kappa$ and $2T$, of a graph in
which they only have one vertex in common, and let $\Sigma$ be the corresponding edge shift. Each
$\omega\in\Sigma$ is one of these concatenations, and we denote by $\theta(\omega)$ the unique point
given by \eqref{S6:tracing} for the corresponding sequence. By uniqueness,
$\theta\colon\Sigma\to M$ is continuous and satisfies $\theta\circ\sigma=f\circ\theta$.

For $j\geq1$, let $\Sigma_j\subset\Sigma$ be the set of bi-infinite concatenations of $a^jb$ and
$a^{j+1}b$. These are the subshifts of finite type obtained in the proof of Lemma~\ref{S6:SFT} for the
loops $a$ and $b$. We set $\Sigma'=\bigcup_{j\geq1}\Sigma_j$.

\begin{claim}\label{S6:injective}
The restriction of $\theta$ to $\Sigma'$ is injective.
\end{claim}

\begin{proof}
Let $\omega,\omega'\in\Sigma'$ be such that $\theta(\omega)=\theta(\omega')$ and let $(y_k)$ and
$(y_k')$ be the associated sequences. By \eqref{S6:tracing}, one has $d(y_k,y_k')\leq2\eta<\rho$ for
every $k\in\mathbb{Z}$. By the definition of $\rho$, we have $y_k=z$ if and only if $y'_k=z$. But the
point $z$ appears exactly once in $b$ and does not appear in $a$. So, the copies of $b$ occur at the
same positions in $\omega$ and in $\omega'$. Since both sequences contain infinitely many copies of
$b$ in the past and in the future, and the positions between them are filled with copies of $a$, we
conclude that $\omega=\omega'$.
\end{proof}

For each $i=1,\dots,n+1$, set $\Lambda_i:=\theta(\Sigma_{2i})$. By Claim~\ref{S6:injective}, $\theta$
is a conjugacy between $\Sigma_{2i}$ and $f|_{\Lambda_i}$, and the sets $\Lambda_i$ are pairwise
disjoint, because so are the sets $\Sigma_{2i}$. In addition, by \eqref{S6:tracing} each $\Lambda_i$ is
a compact invariant set contained in the $\eta$-neighbourhood of $K$, and hence it is hyperbolic. The
statement about the entropies was obtained in the proof of Lemma~\ref{S6:SFT}.
\end{proof}

We are now in a position to prove the horseshoe criterion stated in the introduction.

\begin{theorem}\label{S6:horseshoe}
Let $f\colon M\to M$ be an entropy-expansive $C^1$ diffeomorphism and let
$0<\beta_0<\beta_1<\cdots<\beta_n$.
\begin{enumerate}
  \item If $\Lambda_1,\dots,\Lambda_{n+1}$ are pairwise disjoint locally maximal hyperbolic sets with
  distinct positive entropies then, up to relabelling them, there is a continuous potential satisfying
  items (1)--(3) of Theorem \ref{thm:main} for these sets.
  \item If $f$ has a hyperbolic periodic point with a transverse homoclinic intersection, then there
  are sets as in item (1) which are conjugate to transitive subshifts of finite type. In this case,
  exactly two pure phases coexist at each $\beta_i$.
\end{enumerate}
\end{theorem}

\begin{proof}
Since $M$ is compact and $f$ is a $C^1$ diffeomorphism, $f$ is Lipschitz. By item (2) of
Lemma~\ref{S6:pieces}, the sets in item (1) are sharply isolated, and the result follows from
Theorem \ref{thm:main}. To prove item (2), take the sets $\Lambda_i$ given by
Proposition~\ref{S6:disjoint}. By item (2) of Lemma~\ref{S6:pieces}, they are sharply isolated and, in
particular, locally maximal. So, item (1) applies. The last assertion holds because each
$f|_{\Lambda_i}$ has a unique measure of maximal entropy \cite{Par64}.
\end{proof}

Let us now see that Theorem~\ref{S6:horseshoe} applies to the systems listed in
Corollary \ref{cor:horseshoe}.

\begin{corollary}\label{S6:smooth}
Item (2) of Theorem~\ref{S6:horseshoe} applies to the following diffeomorphisms:
\begin{enumerate}
  \item[(a)] Anosov diffeomorphisms. If $f$ is transitive, then the phase-separation intervals are of
  deficit type and the potential cannot be chosen H\"older continuous;
  \item[(b)] partially hyperbolic diffeomorphisms whose centre bundle splits into one-dimensional
  dominated subbundles, as soon as they have a hyperbolic periodic point with a transverse homoclinic
  intersection.
\end{enumerate}
\end{corollary}

\begin{proof}
Any Anosov diffeomorphism $f$ is expansive, and hence entropy-expansive. Since
$h_{\mathrm{top}}(f)>0$, some basic set of its spectral decomposition is not a periodic orbit, and
the periodic points of this basic set have transverse homoclinic intersections \cite{BowLNM}. If $f$
is transitive, then the ergodic measures are dense in $\mathcal{M}_f(M)$ \cite{Sigmund70}, so that the
phase-separation intervals are of deficit type by Theorem \ref{thm:mechanisms}. In addition, every H\"older
potential has a unique equilibrium state \cite{BowLNM}, while $\beta_i\varphi$ has two pure phases.
This proves item (a). Item (b) follows since these diffeomorphisms are entropy-expansive by
\cite{DFPV12}.
\end{proof}

\subsection{Shifts on $\mathbb{Z}^d$ and the Ising model}\label{S6:ising}
We finish this section by applying Theorem \ref{thm:separation} to the model that motivates our terminology.
Let $d\geq2$, let $X=\{-1,1\}^{\mathbb{Z}^d}$ and let $\sigma=(\sigma^{v})_{v\in\mathbb{Z}^d}$ be the
shift action of $\mathbb{Z}^d$ on $X$. We denote by $\mathcal{M}_{\sigma}(X)$ and
$\mathcal{M}^{e}_{\sigma}(X)$ the sets of invariant and of ergodic measures of this action, and by
$h_{\mu}(\sigma)$ the entropy of $\mu\in\mathcal{M}_{\sigma}(X)$. For any continuous potential
$\psi\colon X\to\mathbb{R}$, the variational principle holds
\[
  P_{\mathrm{top}}(\sigma,\psi)=\sup\left\{h_{\mu}(\sigma)+\int\psi\,d\mu:
  \mu\in\mathcal{M}_{\sigma}(X)\right\},
\]
and the entropy map $\mu\mapsto h_{\mu}(\sigma)$ is affine, upper semicontinuous and integrates along
ergodic decompositions \cite{Israel79,Ru78}.

First, let us explain how Theorem \ref{thm:separation} reads in this setting. Fix a continuous potential
$\psi$, which will be called the reference potential. For a continuous potential $\varphi$, let us
consider the functions
\[
  P_{\psi,\varphi}(t)=P_{\mathrm{top}}(\sigma,\psi+t\varphi)
\]
and
\[
  I_{\psi,\varphi}(\alpha)=\sup\left\{h_{\mu}(\sigma)+\int\psi\,d\mu:
  \mu\in\mathcal{M}_{\sigma}(X),\ \int\varphi\,d\mu=\alpha\right\}.
\]
We say that $J=[b,c]\subset\operatorname{Dom}(I_{\psi,\varphi})$, with $b<c$, is a phase-separation
interval for $\varphi$ relative to $\psi$ if
\[
  h_{\mu}(\sigma)+\int\psi\,d\mu<I_{\psi,\varphi}\left(\int\varphi\,d\mu\right)
  \quad\text{for every }\mu\in\mathcal{M}^{e}_{\sigma}(X)\text{ such that }
  \int\varphi\,d\mu\in(b,c).
\]
The proofs of Theorem~\ref{thm:subdiff} and of Theorem \ref{thm:separation} only use that the entropy map is affine,
upper semicontinuous and integrates along ergodic decompositions. Since the map
$\mu\mapsto h_{\mu}(\sigma)+\int\psi\,d\mu$ has the same properties, both results remain valid if we
replace $P_{\varphi}$ and $I_{\varphi}$ by $P_{\psi,\varphi}$ and $I_{\psi,\varphi}$, and the pure
phases of $t\varphi$ by the ones of $\psi+t\varphi$.

Now, let us recall the ferromagnetic nearest-neighbour Ising model. For $\beta>0$, consider the
potentials
\[
  \psi_{\beta}(x)=\beta\sum_{i=1}^{d}x_0x_{e_i}\quad\text{and}\quad\varphi(x)=x_0,
\]
where $e_1,\dots,e_d$ is the canonical basis of $\mathbb{Z}^d$. Here $\beta$ is the inverse
temperature, $\varphi$ is the spin at the origin and the parameter $t$ of $\psi_{\beta}+t\varphi$ is
$\beta$ times the external magnetic field. By the theorems of Dobrushin and of Lanford and Ruelle, the
equilibrium states of $\psi_{\beta}+t\varphi$ are exactly the translation-invariant Gibbs states of the
model \cite{Israel79,Ru78}. Let $\mu_{\beta}^{+}$ and $\mu_{\beta}^{-}$ be the plus and the minus phases at
zero external field, and let
\[
  m^{*}(\beta)=\int\varphi\,d\mu_{\beta}^{+}=-\int\varphi\,d\mu_{\beta}^{-}
\]
be the spontaneous magnetization. There is a critical value $0<\beta_c<\infty$, which depends on $d$,
such that $m^{*}(\beta)>0$ for every $\beta>\beta_c$.

\begin{theorem}\label{S6:thmising}
Let $d\geq2$ and $\beta>\beta_c$. Then it holds:
\begin{enumerate}
  \item the pure phases of $\psi_{\beta}$ are $\mu_{\beta}^{+}$ and $\mu_{\beta}^{-}$, and
  $\partial P_{\psi_{\beta},\varphi}(0)=[-m^{*}(\beta),m^{*}(\beta)]$;
  \item $[-m^{*}(\beta),m^{*}(\beta)]$ is a phase-separation interval for $\varphi$ relative to
  $\psi_{\beta}$, and it is of deficit type. Precisely, for every
  $\alpha\in(-m^{*}(\beta),m^{*}(\beta))$ there are ergodic measures with average $\alpha$, and
  every ergodic measure $\mu$ with $\int\varphi\,d\mu=\alpha$ satisfies
  \[
    h_{\mu}(\sigma)+\int\psi_{\beta}\,d\mu<P_{\mathrm{top}}(\sigma,\psi_{\beta})
    =I_{\psi_{\beta},\varphi}(\alpha);
  \]
  \item the function $t\mapsto P_{\mathrm{top}}(\sigma,\psi_{\beta}+t\varphi)$ is not differentiable at
  $t=0$ and is analytic on $\mathbb{R}\setminus\{0\}$.
\end{enumerate}
\end{theorem}

\begin{proof}
For $\beta>\beta_c$, every translation-invariant Gibbs state at zero external field is a convex
combination of $\mu_{\beta}^{+}$ and $\mu_{\beta}^{-}$. This was proved by Aizenman \cite{Aizenman80} and
Higuchi \cite{Higuchi81} for $d=2$, and by Bodineau \cite{Bodineau06} for $d\geq3$. Hence, the equilibrium states
of $\psi_{\beta}$ are the measures $s\mu_{\beta}^{+}+(1-s)\mu_{\beta}^{-}$, with $s\in[0,1]$. Since
$\mu_{\beta}^{+}$ and $\mu_{\beta}^{-}$ are ergodic and distinct, they are the pure phases of
$\psi_{\beta}$. Moreover, the averages of $\varphi$ with respect to the equilibrium states of
$\psi_{\beta}$ fill the interval $[-m^{*}(\beta),m^{*}(\beta)]$. So, item (1) follows from the relative
version of Theorem~\ref{thm:subdiff}.

By item (1), no pure phase of $\psi_{\beta}$ has its average of $\varphi$ in
$(-m^{*}(\beta),m^{*}(\beta))$. Therefore, $J=[-m^{*}(\beta),m^{*}(\beta)]$ and $t_0=0$ satisfy item
(2) of Theorem \ref{thm:separation}, and we conclude that $J$ is a phase-separation interval for $\varphi$ relative
to $\psi_{\beta}$. In addition, if $\alpha\in J$ and
$\mu=s\mu_{\beta}^{+}+(1-s)\mu_{\beta}^{-}$ satisfies $\int\varphi\,d\mu=\alpha$, then
\[
  P_{\mathrm{top}}(\sigma,\psi_{\beta})=h_{\mu}(\sigma)+\int\psi_{\beta}\,d\mu
  \leq I_{\psi_{\beta},\varphi}(\alpha)\leq P_{\mathrm{top}}(\sigma,\psi_{\beta}).
\]
To see that $J$ is of deficit type, notice that for each $\alpha\in J$ the Bernoulli measure
which gives weight $(1+\alpha)/2$ to the symbol $1$ is ergodic and has average $\alpha$. This proves
item (2).

Finally, $P_{\psi_{\beta},\varphi}$ is not differentiable at $0$, because
$\partial P_{\psi_{\beta},\varphi}(0)$ is not a singleton. The analyticity for $t\neq0$ is the
theorem of Lee and Yang \cite{LeeYang52}.
\end{proof}

Let us spend some words on the previous theorem. As we mentioned in the introduction, here the deep
part is the description of the translation-invariant Gibbs states, and the role of
Theorem \ref{thm:separation} is to express it as a property of the ergodic measures. Below the critical
temperature, a translation-invariant state with intermediate magnetization
$\alpha\in(-m^{*}(\beta),m^{*}(\beta))$ which maximizes $h_{\mu}(\sigma)+\int\psi_{\beta}\,d\mu$
must be the mixture
\[
  \frac{m^{*}(\beta)+\alpha}{2m^{*}(\beta)}\,\mu_{\beta}^{+}+
  \frac{m^{*}(\beta)-\alpha}{2m^{*}(\beta)}\,\mu_{\beta}^{-},
\]
and every ergodic state with this magnetization has a deficit. We also remark that both $\psi_{\beta}$
and $\varphi$ are locally constant, although the phase separation is of deficit type. So, the
regularity obstruction found for transitive hyperbolic systems in
Corollary~\ref{S6:smooth} is a one-dimensional phenomenon.

\section*{Acknowledgments.}
This paper is part of the PhD. thesis of Walter Britto submitted to the Institute of  Mathematics of UFRJ. The authors are grateful for Professor Paulo Varandas whose valuable suggestions  helped us to refine this work. 
Alexander Arbieto was partially supported by CAPES– Finance Code 001, CNPq Grant 307877/2025-6, PRONEX-Dynamical Systems and FAPERJ “Programa Cientista do Nosso Estado", E-26/201.181/2022 and E-26/200.281/2026. Walter Britto was partially supported by CAPES from Brazil.  Elias Rego was partially supported by the NNSFC Grant No. W2633032
and the Fundamental Research Funds for the Central Universities Grant No. DUT26RC(3)140 from China.

\bibliographystyle{amsplain}
\bibliography{referencias}

\end{document}